\documentclass[oneside,a4paper,11pt]{article}

\usepackage[
    backend=biber,
    style=numeric,
    sorting=none,
    giveninits=true,
    maxbibnames=99,
    date=year,
    doi=true,
]{biblatex}

\renewbibmacro*{in:}{}

\DeclareFieldFormat{title}{``#1''}

\DeclareFieldFormat{volume}{\mkbibbold{#1}}
\renewbibmacro*{volume+number+eid}{%
  \iffieldundef{volume}
    {}
    {\mkbibbold{\printfield{volume}}}%
  \iffieldundef{number}
    {}
    {\mkbibparens{\printfield{number}}}%
  \setunit{\addcomma\space}%
  \printfield{eid}}

\DeclareFieldFormat{pages}{#1}

\renewbibmacro*{date}{%
    \printdate%
    \setunit{\addspace}%
}

\AtEveryBibitem{%
    \clearlist{language}%
    \clearfield{issn}%
    \clearfield{isbn}%
    \clearfield{month}%
}

\renewbibmacro*{doi}{%
    \setunit{\addspace}%
    \printfield{doi}%
}

\DeclareFieldFormat{edition}{#1\addspace ed.,}

\renewbibmacro*{issue+date}{%
  \ifentrytype{article}
    {} 
    {%
      \iffieldundef{issue}
        {}
        {\printfield{issue}\setunit*{\addspace}}%
      \usebibmacro{date}%
    }%
}

\renewbibmacro*{note+pages}{%
  \ifentrytype{article}
    {%
      \printfield{pages}%
      \iffieldundef{year}
        {}
        {\setunit{\addspace}\printtext{(}\printfield{year}\printtext{)}}%
      \iffieldundef{note}
        {}
        {\setunit{\addcomma\addspace}\printfield{note}\newunit}%
    }
    {\printfield{note}\newunit\printfield{pages}} 
}

\usepackage{graphicx}
\usepackage[usenames,dvipsnames]{xcolor}
\usepackage{amsmath,amssymb,amsthm,bm}
\usepackage{authblk}
\usepackage{url}
\usepackage{accents}
\usepackage{textgreek}

\usepackage[
    textheight=216mm,
    textwidth=145mm,
    voffset=0mm,
    hoffset=0mm
]{geometry}

\usepackage[colorlinks=true, linkcolor=blue, citecolor=blue, urlcolor=blue]{hyperref}

\newtheorem{theorem}{Theorem}[section]
\newtheorem{lemma}[theorem]{Lemma}
\newtheorem{proposition}[theorem]{Proposition}
\newtheorem{corollary}[theorem]{Corollary}

\theoremstyle{remark}%
\newtheorem{remark}[theorem]{Remark}

\theoremstyle{definition}%

\numberwithin{equation}{section}

\makeatletter
\def\Authorfont{\reset@font\fontsize{12bp}{14.5bp}\selectfont\titraggedcenter}%
\makeatother

\newcommand{\R}{\mathbb{R}}

\def\D{\mathrm{d}}

\newcommand{\ftext}[1]{\kern0.65em\mbox{#1\/}\kern0.5em}

\renewcommand{\Im}{\operatorname{Im}}

\begin{document}

\baselineskip=4.4mm

\date{}

\newcommand{\emailnote}[1]{\textsuperscript{*}\footnotetext[1]{#1}}

\title{Branches of water waves with variable period\\ on the vortical flow with critical layers}

\author[1]{Vladimir Kozlov}
\author[2]{Oleg Motygin}


\affil[1]{Department of Mathematics, Link\"oping University, Link\"oping, SE-581 83, Sweden}

\affil[2]{Institute for Problems in Mechanical Engineering, Russian Academy of Sciences, St~Petersburg, 199178, Russia\protect\\[2mm]
{\small{}E-mail: \protect\href{mailto:vladimir.kozlov@liu.se}{vladimir.kozlov@liu.se}, \protect\href{mailto:mov@ipme.ru}{mov@ipme.ru}, \protect\href{mailto:o.v.motygin@gmail.com}{o.v.motygin@gmail.com}}}

\maketitle

\vspace{-12mm}

\begin{abstract} We consider water waves in a 2D channel with a general free surface that is allowed to be overhanging. We construct global branches of waves bifurcating from laminar flows with a variable period and a fixed Bernoulli constant. Typically, a conformal change of variables is used to reformulate the problem within a fixed rectangular domain. Here, we introduce an alternative change of variables to avoid keeping the conformal mean depth constant along bifurcation branches, which is a requirement when applying a conformal map. This approach allows us to keep the Bernoulli constant fixed along the bifurcating branch and treat the period as the sole bifurcation parameter. The class of vorticities covered by our study permits the existence of stagnation points and critical layers within the flow.

{\small

\vspace{2mm}


}

\end{abstract}

\section{Introduction}
We consider steady water waves on vortical flows, allowing for the existence of stagnation points and critical layers within the flow and on the bottom. We also allow the water surface to be overhanging. Our aim is to construct global branches of water waves bifurcating from laminar flows. The main contribution of this paper is a new change of variables that avoids the need to keep the conformal mean depth constant along bifurcation branches, which is a requirement when applying a conformal map. For the construction of global branches of water waves, only a few bifurcation parameters are available if the vorticity is fixed: the Bernoulli constant, the relative mass flux, and the flow force. If the conformal mean depth must remain constant along the bifurcation branch, the number of available parameters is reduced. Another novel result is the construction of bifurcating branches of waves where the wave period is chosen as the bifurcation parameter while the Bernoulli constant and the relative mass flux remain unchanged along the branch.
The vorticity distributions treated in our analysis permit the presence of stagnation points and critical layers within the flow. Here, we utilize the analytic bifurcation theory developed by Dancer~\cite{Dan} and Buffoni and Toland~\cite{BTT}.

Various methods for constructing large-amplitude water waves on vortical flows have been developed; see, for example, Haziot et al.~\cite{HSTW}. These methods are based on changes of variables that allow one to reduce the general problem to a different non-linear problem in a fixed rectangular domain. After that, one can apply various abstract bifurcation results to construct global branches of solutions to a nonlinear operator equation with a parameter. In the irrotational case, one can use tools of complex analysis, which cannot be applied in the rotational case (see~\cite{Tol, Gr}). The first breakthrough was made by Constantin and Strauss~\cite{CSst}, who reduced the problem to a nonlinear operator equation in a strip by using the semi-hodograph transformation and obtained global branches of water waves. However, their approach is restricted to unidirectional flows and to free surfaces that can be represented as graphs of the horizontal variable.

In the case where the free surface can be represented as a graph of the horizontal variable but stagnation points and critical layers inside the domain are allowed, many authors have used a flattening transform, which is nothing more than a scaling of the vertical coordinate. Unfortunately, these methods cannot be applied in the case of an overhanging free surface. In the general case of an overhanging free surface on flows with internal stagnation points and critical layers, a conformal change of variables can be applied instead.
The pioneering works in this direction are Constantin and Varvaruca~\cite{CVar} and Constantin, Strauss, and Varvaruca~\cite{CSrVar}, who considered constant vorticity and water waves of a fixed period. The case of general vorticities and flows with internal stagnation points and critical layers was subsequently considered by Wahl\'{e}n and Weber~\cite{WW}. A constructive existence proof for overhanging periodic gravity water
waves with constant vorticity was provided by Cadiot and Haziot~\cite{CadHaz}.
However, the application of a conformal change of variables requires keeping the conformal mean depth constant along bifurcation branches. Here, we present an alternative change of variables that can be applied without any restrictions on the mean depth. This is important when the Bernoulli constant and the relative mass flux are fixed and the sole parameter of the problem along the bifurcation branches is the period. Finally, the bifurcating branch of water waves with a variable period in the case where the free surface is a graph of a function and the flow is unidirectional was considered by Kozlov and Lokharu~\cite{KL1} and \cite{KL2}.

In Sect.~\ref{Sect1a} we define our new change of variables as solutions to a mixed boundary value problem for harmonic functions and prove that they satisfy the scaled Cauchy--Riemann equations. In the next Sect.~\ref{Sect2a} we present and analyze the inverse change of variables. In Sect.~\ref{Sect3a} we provide several analytic formulas for the inverse mapping. In Sect.~\ref{Sect4a} we rewrite the operators of the problem in the new variables. The Fr\'{e}chet derivative and its properties are presented in Sect.~\ref{Sect5a} and Sect.~\ref{Sept5a}. In particular, we derive there a representation of the Fr\'{e}chet derivative in physical $(x,y)$ variables as a self-adjoint operator.
 Laminar solutions of the water wave problem are described in Sect.~\ref{SectOkt15a} and the corresponding dispersion equation can be found in Sect.~\ref{SectOkt26a}. The main result of the paper is formulated in Sect.~\ref{Sect7a}. Sect.~\ref{S16a} is devoted to the proof of Theorem~\ref{TA17a}. The proof is based on the classical bifurcation Theorem~\ref{TA17aa}, proved in the works of
Dancer~\cite{Dan} and Buffoni and Toland~\cite{BTT}; see Sect.~\ref{S16aa}. Sects.~\ref{SN27a}--\ref{S16ac} verify the conditions of Theorem~\ref{TA17aa} and Sect.~\ref{S16ad} completes the proof of Theorem~\ref{TA17a}. The case where the bifurcating curve cannot be periodic is discussed in Sect.~\ref{S16b}.

\section{Formulation and a new change of variables}

\subsection{Formulation of the problem}

We consider steady surface waves in a two-dimensional channel bounded below by a flat,
rigid bottom and above by a free surface that does not touch the bottom. Surface tension is neglected and the water motion can be rotational.
In an appropriate Cartesian coordinate system $(x,y)$, the bottom coincides with the line
$y=0$ and gravity acts in the negative $y$-direction. We choose a frame of reference such that both the velocity field and the free surface $S$ are time-independent, with $S$ located in the half-plane $y>0$. We will always assume that
\begin{equation}\label{Okt10aa}
\begin{aligned}
&\mbox{the curve $S$ is simple (non-self-intersecting), $\Lambda$-periodic,}\\
&\mbox{even with respect to the $x$-variable and located in the half-plane $y>0$}.
\end{aligned}
\end{equation}

\begin{figure}[t!]
\centering\vspace{1.25mm}
\includegraphics[width=114mm]{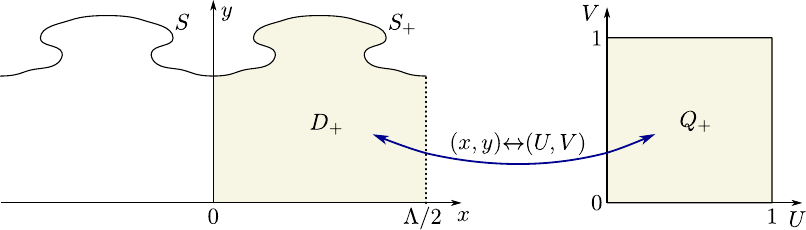}\vspace{-1mm}
 \caption{Parametrization of $D$. First, we parametrize $D_{+}$ by $Q_{+}$, and then extend it to a parametrization of $D$ by $Q$ using periodicity.}
\label{fig:1}
\end{figure}

Let $D$ be a strip-like domain in $\R^2$, bounded from below by the bottom $y=0$ and from above by the curve $S$.
One can verify that the domain $D$ is periodic with the period $\Lambda$ and even, which means that $(x,y)\in D$ if and only if $(x+\Lambda,y)\in D$ and $(-x,y)\in D$. Denote
\begin{equation*}
D_\Lambda=\{(x,y)\,:\,(x,y)\in D, -\Lambda/2<x<\Lambda/2\}.
\end{equation*}
Then
\begin{equation*}
D=\bigcup_{j=-\infty}^\infty \overline{D_j},\quad D_j=\{(x,y)\,:\,(x-j\Lambda,y)\in D_\Lambda \}.
\end{equation*}

To describe the flow inside $D$, we will use the stream function $\psi$. The function $\psi$, after a certain scaling, satisfies the following free-boundary problem (see for example~\cite{KN14}):
\begin{equation}\label{K2a}
\begin{aligned}
&\Delta \psi+\omega(\psi)=0 \ftext{in} D,\\
&\frac{1}{2}|\nabla\psi|^2+y=R \ftext{on} S,\\
&\psi=1 \ftext{on} S,\\
&\psi=0 \ftext{for} y=0,
\end{aligned}
\end{equation}
where $\omega$ is a vorticity function and $R$ is the Bernoulli constant.
We assume that the function $\omega$ is real-analytic and the function $\psi$ is even and $\Lambda$-periodic with respect to~$x$.

\subsection{Change of variables}\label{Sect1a}

Let
\[
D_+=\{ (x,y)\in D\,:\,0<x<\Lambda/2\},\quad S_+=\{ (x,y)\in S\,:\,0<x<\Lambda/2\}
\]
and
\[
Q=\{(U,V)\,:\, -\infty<U<\infty,\;0<V<1\},\quad Q_{+}=\{(U,V)\,:\, 0<U<1,\;0<V<1\}.
\]

Let us introduce two functions $V$ and $U$. The first one satisfies
\begin{equation*}
\begin{aligned}
&\Delta V=0 \ftext{in} D_+,\\
&V=1 \ftext{on} S_+,\\
&V=0 \ftext{for} y=0,\\
&\partial_x V(0,y)=0,\quad\partial_x V(\Lambda/2,y)=0
\end{aligned}
\end{equation*}
and the second solves the following problem
\begin{equation*}
\begin{aligned}
&\Delta U=0 \ftext{in} D_+,\\
&\partial_\nu U=0 \ftext{on} S_+,\\
&\partial_y U=0 \ftext{for} y=0,\\
&U(0,y)=0,\quad U(\Lambda/2,y)=1,
\end{aligned}
\end{equation*}
where $\nu=(\nu_x,\nu_y)$ is the outward normal to $S_+$.
Certainly these problems are uniquely solvable. By the maximum principle
\[
0<V(x,y)<1 \ftext{and\,} 0<U(x,y)<1 \ftext{in} D_+.
\]
Therefore, see Fig.~\ref{fig:1},
\[
(U,V):D_+\rightarrow Q_+.
\]
\begin{lemma}
 There exists a positive $\kappa$ such that
 \begin{equation}\label{Okt7a}
 V_x=-\kappa U_y,\quad V_y=\kappa U_x.
 \end{equation}
\end{lemma}
\begin{proof} Let $\widehat{U}$ satisfy $-\kappa \widehat{U}_y=V_x$ and $\kappa \widehat{U}_x=V_y$ for some $\kappa\neq 0$. Since $V$ is harmonic in $\overline{D_+}$, this system of equations is solvable, and its solution satisfies
\begin{equation*}
\begin{aligned}
&\Delta \widehat{U}=0 \ftext{in} D_+,\\
&\partial_\nu \widehat{U}=0 \ftext{on} S_+,\\
&\partial_y \widehat{U}=0 \ftext{at} y=0,\\
&\widehat{U}(0,y)=c_1,\quad\widehat{U}(\Lambda/2,y)=c_2.
\end{aligned}
\end{equation*}
By adding a constant to $\widehat{U}$, we may assume that $c_1=0$. By choosing \(\kappa \) appropriately, we can ensure that \(c_2=1\), which implies that $\widehat{U}=U$.

Now the function $W=\kappa U$ is a harmonic conjugate to  $V$. By the Hopf maximum principle, $\partial_yV(x,0)>0$ for $x\in (0,\Lambda/2)$. Therefore,
\begin{equation*}
\kappa=W(\Lambda/2,0)=\int_0^{\Lambda/2}W_x(x,0)\,\D x=\int_0^{\Lambda/2}V_y(x,0)\,\D x>0.
\end{equation*}
 This proves that $\kappa>0$.
\end{proof}

\begin{remark}\label{RN9a}
The function\/ $V$ can be extended to the whole\/ $D$ as an even, $\Lambda$-periodic function, which satisfies the same equation inside\/ $D$ and the same boundary conditions on\/ $S$ and on\/ $y=0$. The function\/ $U$ can be represented as\/ $U=\widehat{U}+\frac{2x}{\Lambda}$, where\/ $\widehat{U}$ is an odd, $\Lambda$-periodic function solving the problem
\begin{equation*}
\begin{aligned}
&\Delta \widehat{U}=0 \ftext{in} D,\\
&\partial_\nu\widehat{U}+\frac{2\nu_x}{\Lambda} =0 \ftext{on} S,\\
&\partial_y \widehat{U}=0 \ftext{for} y=0.
\end{aligned}
\end{equation*}
So we have
\begin{equation*}
\widehat{U}(x+j\Lambda,y)=\widehat{U}(x,y) \ftext{and\,} V(x+j\Lambda,y)=V(x,y),
\end{equation*}
for every $j\in\mathbb{Z}$.
\end{remark}

This remark motivates the introduction of the following functional spaces.

We denote by $C^{k,\alpha}_{\Lambda,e}(\overline{D})$, $k=0,1,\ldots$, $\alpha\in(0,1)$, the space of $\Lambda$-periodic, even functions defined in $\overline{D}$ and by $C^{k,\alpha}_{\Lambda,odd}(\overline{D})$ the set of $\Lambda$-periodic, odd functions. We will use also notations $C^{k,\alpha}_{\Lambda,e}(\overline{D_+})$ and $C^{k,\alpha}_{2,e}(\overline{Q_+})$ for the restrictions of the functions from $C^{k,\alpha}_{\Lambda,e}(\overline{D})$ and $C^{k,\alpha}_{2,e}(\overline{Q_+})$ to $D_+$ and $Q_+$ respectively.

\begin{proposition}\label{Nov11a} Assume that
\begin{equation*}
S\in C^{k,\alpha} \ftext{for some} k\geq 1 \ftext{and\,} \alpha\in (0,1),
\end{equation*}
and also $S$ satisfies \eqref{Okt10aa}.
Then
\begin{equation*}
(\widehat{U},V)\in C^{k,\alpha}_{\Lambda,odd}(\overline{D})\times C^{k,\alpha}_{\Lambda,e}(\overline{D}).
\end{equation*}
Moreover, the mapping
\begin{equation}\label{Nov11aa}
(U,V)\,:\,\overline{D_+}\rightarrow \overline{Q_+}
\end{equation}
is an isomorphism of class $C^{k,\alpha}$ and
\begin{equation}\label{Sep29ac}
|\nabla V|^2=\kappa^2|\nabla U|^2\neq 0.
\end{equation}
\end{proposition}
\begin{proof} Since the functions $V$ and $\widehat{U}$ are periodic and satisfy an elliptic boundary value problem in $D$ with Dirichlet and Neumann boundary conditions respectively, these functions belong to the H\"{o}lder spaces $C^{k,\alpha}(\overline{D})$ by well-known solvability results in $C^{k,\alpha}(\overline{D})$ spaces.

Let us prove \eqref{Sep29ac}. First, we note that $\partial_n V>0$ on $S$ and $\partial_yV>0$ at $y=0$ according to the Hopf maximum principle. This implies that $0<V<1$ inside $D$.

Assume that $\nabla V(x_0,y_0)=0$ at some point $(x_0,y_0)$ in $D_+$. Then
\[
V(x,y)=c_0+c_1r^m\sin(m\theta+c_2)+O\bigl(r^{m+1}\bigr)
\]
for some $m\geq 2$, $c_1\neq 0$ and $c_0\in (0,1)$. Hence, there are $2m$ sectorial domains $K_j$ and $M_j$, $j=1,\ldots,m$, located in $r<\varepsilon$, where $r$ and $\theta$ are polar coordinates centered at $(x_0,y_0)$, such that $V>c_0$ in $K_j$ and $V<c_0$ in $M_j$. Let ${\mathcal Z}=\{(x,y)\in D_\Lambda\;:\;V(x,y)=c_0\}$ and let ${\mathcal K}_j$ and ${\mathcal M}_j$ be connected components of $D_+\setminus {\mathcal Z}$ containing $K_j$ and $M_j$ respectively. Clearly the sets ${\mathcal K}_j$ and ${\mathcal M}_n$ are disjoint.
Let us show that the sets ${\mathcal K}_j$ and ${\mathcal K}_n$ are disjoint also if $j\neq n$. Indeed, assume that ${\mathcal K}_j={\mathcal K}_n$. Then any two points $P_j\in K_j$ and $P_n\in K_n$ can be connected by a continuous curve. This leads to the existence of a component ${\mathcal M}_s$  whose closure lies strictly inside
 $D$. But this implies $V=c_0$ in ${\mathcal M}_s$ and hence everywhere. Similarly it can be shown that the sets ${\mathcal M}_j$ and ${\mathcal M}_n$ are disjoint if $j\neq n$. Next, the boundaries of ${\mathcal K}_j$ and ${\mathcal M}_j$, where $V=c_0$, cannot touch $S$ and the bottom $y=0$. Therefore the boundaries of these sets are curves with endpoints at $x=0$ and $x=\Lambda/2$. But if there are more than one such curve, then there exists a component separated from the boundary of $D$ and, as a consequence, the function $V$ must be equal to $c_0$ inside this domain and everywhere. Therefore there is only one such line, which means that $m=1$. This contradiction proves \eqref{Sep29ac}.

Now we can consider the curves $V=c$, $c\in [0,1]$. For $c=0$ this is the bottom $y=0$ and for $c=1$ this is the free surface $S$. If $c\in (0,1)$ then the curve is regular (the gradient of $V$ is nonzero) with two endpoints, one on the line $x=0$ and the other on $x=\Lambda/2$. When $c$ increases from $0$ to $1$ the curve moves up and sweeps out the entire domain  $D$.

The same properties hold for the  function $U$ and the curves $U=c$, $c\in [0,1]$. This implies that the mapping \eqref{Nov11aa} is an isomorphism.
\end{proof}

\subsection{Inverse change of variables}\label{Sect2a}

Since the mapping \eqref{Nov11aa} is an isomorphism the inverse mapping satisfies the relations
\begin{equation*}
x_UU_x+x_VV_x=1,\;\;x_UU_y+x_VV_y=0 \ftext{and\,} y_UU_x+y_VV_x=0,
\;\;y_UU_y+y_VV_y=1.
\end{equation*}
Therefore
\begin{equation}\label{Okt9a}
x_V=\frac{1}{\boldsymbol\delta}U_y,\quad x_U=-\frac{1}{\boldsymbol\delta}V_y,
\quad y_V=-\frac{1}{\boldsymbol\delta}U_x,\quad y_U=\frac{1}{\boldsymbol\delta}V_x,
\end{equation}
where
\begin{equation*}
\boldsymbol{\delta}=-\frac{1}{\kappa}|\nabla V|^2=-\Bigl(\frac{1}{\kappa}y_U^2+\kappa y_V^2\Bigr)^{-1}
\end{equation*}
or
\[
\boldsymbol\delta=V_xU_y-V_yU_x=(y_Ux_V-x_Uy_V)^{-1}.
\]
Using \eqref{Okt7a} and \eqref{Okt9a}, we get
\begin{equation}\label{Okt14aa}
x_V=-\frac{1}{\kappa}y_U,\quad x_U=\kappa y_V.
\end{equation}
We always assume that $w(U):=y(U,1)>0$ for $U\in\R$.

Using \eqref{Okt14aa}, we obtain the following boundary value problem for the $2$-periodic, even function $y(U,V)$:
\begin{equation}\label{M29a}
\begin{aligned}
&\kappa^2 y_{VV}+ y_{UU}=0 \ftext{in} Q_+,\\
&y(U,0)=0,\\
&y_U(0,V)=y_U(1,V)=0,\\
&y(U,1)=w(U),
\end{aligned}
\end{equation}
where $w$ is a $2$-periodic, even function. For $x(U,V)$ we have the problem
\begin{equation}\label{M29aa}
\begin{aligned}
&\kappa^2 x_{VV}+ x_{UU}=0 \ftext{in} Q_+,\\
&x(0,V)=0,\quad x(1,V)=\Lambda/2,\\
&x_V(U,0)=0,\\
&x_V(U,1)=-\frac{1}{\kappa} w_U(U).
\end{aligned}
\end{equation}
Thus the inverse mapping to \eqref{Nov11aa} is the following
\begin{equation}\label{Nov11ba}
(x,y)\,:\;\overline{Q_+}\rightarrow{D_+}.
\end{equation}
If we assume that $w$ is a restriction to $(0,1)$ of a periodic, even function from $C^{k,\alpha}(\R)$, then \eqref{Nov11ba}
 is a $C^{k,\alpha}$-mapping, which can be extended to the whole $Q$, the function $y$ as an even $2$-periodic function and $x(U,V)=\widehat{x}(U,V)+\frac{\Lambda U}{2}$, where $\widehat{x}$ is odd and $2$-periodic. These functions satisfy
\[
x(U+2j,V)=x(U,V)+j\Lambda \ftext{and\,} y(U+2j,V)=y(U,V).
\]

The upper boundary $S$ of the domain $D$ is described by
\begin{equation}\label{Nov12a}
(x(U,1),y(U,1)),\;\;U\in\R.
\end{equation}

We will denote solutions to the problems \eqref{M29a} and \eqref{M29aa}
by $y=y[w]=y[w](U,V)$ and $x=x[w]=x[w](U,V)$ respectively. This will indicate the dependence of $y$ and $x$ on $w$ if it is needed. The following proposition is a consequence of Proposition~\ref{Nov11a}.

\begin{proposition}\label{POkt14a} Assume that\/ $S$ satisfies \eqref{Okt10aa} and belongs to\/ $C^{k,\alpha}$, $k=1,2,\ldots$, $\alpha\in (0,1)$. Then there exists\/ $w\in C_{2,e}^{k,\alpha}(\R)$ such that
 the mapping
\begin{equation}\label{Okt10ba}
\overline{Q}\ni (U,V)\rightarrow (x(U,V),y(U,V))\in \overline{D}
\end{equation}
is an isomorphism and
\begin{equation}\label{Okt4aa}
\mathfrak{m}:=-\kappa\boldsymbol\delta^{-1}=y_U^2+\kappa^2 y_V^2\neq 0 \ftext{in} \overline{Q}.
\end{equation}
 Moreover, $x(U,V)=\Lambda U/2+\widehat{x}(U,V)$,
\begin{equation*}
\widehat{x}\in C^{k,\alpha}_{2,odd}(\R),\;\;y\in C^{k,\alpha}_{2,e}(\R).
\end{equation*}
The inverse mapping is given by\/ \eqref{Nov11aa}.

\end{proposition}

\begin{remark} The pair\/ $(\kappa U,V)$ defines an analytic mapping from\/ $D_{+}$ to the rectangle $\{(\kappa U,V): (U,V)\in Q_+\}$. Consequently, Propositions~\ref{POkt14a} and~\ref{Nov11a} can be derived from~\cite{CVar}, Thm.~2.2, Appx.~A (see also Lemma 2.1 in~\cite{WW}). However, we provide an independent proof here to keep the presentation self-contained.
\end{remark}

\subsection{Solving the problem (\ref{M29a})}\label{Sect3a}

To solve the problem \eqref{M29a}, we represent the function $w$ as
\[
w(U)=\sum_{k=0}^\infty w_k\cos(k\pi U).
\]
Then
\begin{equation}\label{Sep28b}
y(U,V)=\sum_{k=0}^\infty w_k\,y_k(V)\cos(k\pi U),
\end{equation}
where
\begin{equation}\label{Sep28ba}
y_k(V)=\frac{\sinh(k\pi V/\kappa)}{\sinh(k\pi /\kappa)} \ftext{for} k=1,2,\ldots \ftext{and\,} y_0=V.
\end{equation}
Since $y_V=x_U/\kappa$, we get
\[
\int_0^1y_V(U,1)\,\D U=\frac{1}{\kappa}\int_0^1x_U(U,1)\,\D U,
\]
which implies
\begin{equation*}
w_0=\frac{\Lambda}{2\kappa} \ftext{and\,} w_0=\int_0^1w(U)\,\D U,
\end{equation*}
or
\begin{equation}\label{Jun25a}
\kappa=\kappa(w)=\frac{\Lambda}{2w_0}.
\end{equation}
We note that the mapping is conformal if $w_0=\Lambda/2$.
The derivative of $\kappa$ with respect to $w$ is defined as
\begin{equation}\label{Okt1ca}
\kappa'(v)=
\partial_t\kappa(w+tv)|_{t=0}=-\frac{\Lambda}{2\bigl(\int_0^1w(U)\,\D U\bigr)^2}\int_0^1v(U)\,\D U
=-\kappa\frac{v_0}{w_0}.
\end{equation}

\medskip
\noindent
\textbf{Example}\label{ENo22}.
Let $w=d$, where $d$ is a positive constant. Then
\[
x=\frac{\Lambda}{2}U \ftext{and\,} y=dV.
\]
In this case
\[
\kappa=\frac{\Lambda}{2d}
\]
and hence the mapping is conformal if $2d=\Lambda$.

\medskip
In order to solve the problem \eqref{M29aa}, we represent its solution in the form
\[
x(U,V)=\frac{\Lambda U}{2}+\widehat{x}(U,V).
\]
Then the function $\widehat{x}$ satisfies
\begin{equation*}
\begin{aligned}
&\kappa \widehat{x}_{VV}+\frac{1}{\kappa} \widehat{x}_{UU}=0,\\
&\widehat{x}(0,V)=0,\quad\widehat{x}(1,V)=0,\\
&\widehat{x}_V(U,0)=0,\\
&\widehat{x}_V(U,1)=-\frac{1}{\kappa} w_U(U).
\end{aligned}
\end{equation*}
The solution can be written as
\begin{equation}\label{Okt28a}
\widehat{x}=\sum_{k=1}^\infty w_k \frac{\cosh(k\pi V/\kappa)}{\sinh(k\pi/\kappa)}\sin(k\pi U).
\end{equation}

In the next proposition we present a condition which guarantees that the curve (\ref{Nov12a}) satisfies (\ref{Okt10aa}).

\begin{proposition}\label{POkt26a} Let\/ $\omega>0$ and\/ $\kappa$ be given by \eqref{Jun25a}.
Also let\/ \eqref{Okt4aa} be valid. Then the curve \eqref{Nov12a} is simple, satisfies \eqref{Okt10aa} and the mapping \eqref{Okt10ba} is an isomorphism.
\end{proposition}
\begin{proof} Using (\ref{Sep28b}) and (\ref{Okt28a}), it can be verified the relations (\ref{Okt14aa}) hold.
By the maximum principle, $x(U,V)\in [0,\Lambda/2]$ and $y(U,V)\in [0,\max w]$ for $(U,V)\in \overline{Q_+}$. This mapping can be extended to $Q$ as odd/even functions, respectively, such that $y$ and $\widehat{x}$ are periodic functions and the relation (\ref{Okt14aa}) holds. The mapping (\ref{Okt10ba}) is a local diffeomorphism due to (\ref{Okt4aa}).
By the Hopf maximum principle, $y_V(U,0)>0$ and hence $x_U(U,0)>0$ for all $U\in\R$. Therefore $x(U,0)$ is a strictly monotonic function with respect to $U$ and $y(U,0)=0$.

Let $N(U,V)$ denote the number of preimages of $(x(U,V),y(U,V))$. The function $N$ is a constant due to (\ref{Okt4aa}) and the map $(x(U,V),y(U,V))$ is proper. Since $N(x(U,0),y(U,0))=1$, $N=1$ for all $(U,V)\in \overline{Q}$, which implies that the curve (\ref{Nov12a}) is simple and the mapping (\ref{Okt10ba}) is an isomorphism.
\end{proof}

\medskip
\noindent
Denote by $Y=Y[v]$ and $X=X[v]$ the Fr\'{e}chet derivatives of the function $y$ and $x$ respectively with respect to $w$:
\begin{equation}\label{A3a}
X[v]=\partial_tx[w+tv]|_{t=0} \ftext{and\,} Y[v]=\partial_ty[w+tv]|_{t=0}.
\end{equation}
 They are given by the solutions of the problems
\begin{equation*}
\begin{aligned}
&\kappa^2 Y_{VV}+ Y_{UU}=-2\kappa'(v)\kappa y_{VV},\\
&Y(U,0)=0,\\
&Y_U(0,V)=Y_U(1,V)=0,\\
&Y(U,1)=v(U),
\end{aligned}
\end{equation*}
and
\begin{equation*}
\begin{aligned}
&\kappa^2 X_{VV}+ X_{UU}=-2\kappa'\kappa x_{VV},\\
&X(0,V)=0,\quad X(1,V)=0,\\
&X_V(U,0)=0,\\
&X_V(U,1)=-\frac{1}{\kappa} v_U(U)+\frac{\kappa'}{\kappa^2}w_U.
\end{aligned}
\end{equation*}
Differentiating \eqref{Okt14aa} with respect to $t$ and using \eqref{A3a}, we get
\begin{equation}\label{Sep18a}
X_V=-\frac{1}{\kappa}Y_U+\frac{\kappa'}{\kappa^2}y_U,\quad X_U=\kappa Y_V+\kappa' y_V.
\end{equation}

It will be convenient to present the functions $X$ and $Y$ as
\begin{equation}\label{Okt14b}
X=-\frac{\kappa'}{\kappa}Vx_V+{\widehat X} \ftext{and\,} Y=-\frac{\kappa'}{\kappa}Vy_V+{\widehat Y}.
\end{equation}
Then
\begin{equation}\label{Sept13aa}
\begin{aligned}
&\kappa^2 {\widehat X}_{VV}+ {\widehat X}_{UU}=0,\\
&{\widehat X}(0,V)=0,\quad{\widehat X}(1,V)=0,\\
&{\widehat X}_V(U,0)=0,\\
&{\widehat X}_V(U,1)
=-\frac{1}{\kappa}\Bigl(v+\frac{\kappa'}{\kappa}y_V\Bigr)_U,
\end{aligned}
\end{equation}
where we used that
\begin{equation*}
-\frac{1}{\kappa} v_U(U)+\frac{\kappa'}{\kappa^2}w_U+\frac{\kappa'}{\kappa}(x_V+x_{VV})
=-\frac{1}{\kappa}\Bigl(v+\frac{\kappa'}{\kappa}y_V\Bigr)_U \ftext{for} V=1,
\end{equation*}
 and
\begin{equation}\label{Sep13a}
\begin{aligned}
&\kappa^2 {\widehat Y}_{VV}+{\widehat Y}_{UU}=0,\\
&{\widehat Y}(U,0)=0,\\
&{\widehat Y}_U(0,V)={\widehat Y}_U(1,V)=0,\\
&{\widehat Y}(U,1)=v(U)+\frac{\kappa'}{\kappa}y_V.
\end{aligned}
\end{equation}

Using formulas \eqref{Sep28b} for $y$ and \eqref{Okt1ca} for $\kappa'$, one can verify that
\begin{equation*}
\int_0^1{\widehat Y}(U,1)\,\D U=0
\end{equation*}
and
\begin{equation*}
\widehat{X}_V=-\frac{1}{\kappa}\widehat{Y}_U,\quad \widehat{X}_U=\kappa \widehat{Y}_V.
\end{equation*}

\begin{remark}\label{RN10a} We have defined the functions\/ $x$, $\widehat{x}$, $y$, $X$, $Y$, $\widehat{X}$, $\widehat{Y}$ as solutions to the boundary value problems
 in\/ $Q_+$. However, the functions\/ $y$, $Y$ and\/ $\widehat{Y}$ can be extended to the entire domain\/ $\overline{Q}$ as even, $2$-periodic functions satisfying the same equation in\/ $Q$ and the same boundary conditions at\/ $V=0$ and\/ $V=1$. The functions\/ $\widehat{x}$, $X$ and\/ $\widehat{X}$ can be extended to the entire domain\/ $\overline{Q}$ as odd, $2$-periodic functions satisfying the same equation in\/ $Q$ and the same boundary conditions at\/ $V=0$ and\/ $V=1$. Moreover, if\/ $w\in C^{k,\alpha}_{2,e}(\R)$, $k\geq 1$ and\/ $\alpha\in (0,1)$, then, by
using local estimates, one can show that\/ $y\in C^{k,\alpha}_{2,e}(\overline{Q})$,
$Y,\,\widehat{Y}\in C^{k-1,\alpha}_{2,e}(\overline{Q})$ and\/ $\widehat{x}\in C^{k,\alpha}_{2,odd}(\overline{Q})$, $X,\,\widehat{X}\in C^{k-1,\alpha}_{2,odd}(\overline{Q})$.

\end{remark}

\section{The water wave problem in new variables}

\subsection{The problem (\ref{K2a}) in the $(U,V)$ variables}\label{Sect4a}

We will always assume that
\begin{equation}\label{A3aa}
w(U)>0 \ftext{for all} U \ftext{and\,} \mathfrak{m}\neq 0 \ftext{in} \overline{Q}.
\end{equation}
This implies, in particular, $\kappa>0$ and the curve $S$ given by \eqref{Nov12a} does not self-intersect, see Proposition~\ref{POkt26a}. Another assumption, which will be satisfied in what follows, is
\begin{equation}\label{A3ac}
\psi^2_x+\psi^2_y\neq 0 \ftext{on} S,
\end{equation}
meaning that there are no stagnation points on the free surface $S$.

Let us rewrite the problem \eqref{K2a} in the $(U,V)$ variables. First, we note that
\begin{equation}\label{Sep16aa}
\partial_x^2+\partial_y^2=\frac{1}{\mathfrak{m}}\bigl(\partial_U^2+\kappa^2\partial_V^2\bigr),
\end{equation}
where $\mathfrak{m}$ is given by \eqref{Okt4aa}.

Furthermore,
\begin{equation*}
\psi_x^2+\psi_y^2=\frac{1}{\mathfrak{m}}\bigl(\kappa^2\psi_V^2+\psi_U^2\bigr).
\end{equation*}
Moreover
\begin{equation}\label{Sep22a}
\nabla_{x,y}\psi\cdot\nabla_{x,y} u=\frac{1}{\mathfrak{m}}\bigl(\kappa^2\psi_Vu_V+\psi_Uu_U\bigr).
\end{equation}

The function $\psi$ was given in the beginning of the paper in $(x,y)$ variables. We retain the same notation $\psi(U,V)$ for the function $\psi(x(U,V),y(U,V))$, which should not cause any confusion in what follows.
Using this convention, we rewrite the system \eqref{K2a} in coordinates $(U,V)$ as follows:
\begin{equation}\label{Okt17a}
\begin{aligned}
&\frac{1}{\mathfrak{m}}\bigl(\partial_U^2+\kappa^2\partial_V^2\bigr)\psi
+\omega(\psi)=0 \ftext{in} Q,\\
&\frac{1}{2\mathfrak{m}}\bigl(\kappa^2\psi_V^2
+\psi_U^2\bigr)+y-R=0 \ftext{for} V=1,\\
&\psi(U,0)=0,\\
&\psi(U,1)=1.
\end{aligned}
\end{equation}
The surface $S$ is given by \eqref{Jul28a}.

In this formulation, problem \eqref{Okt17a} is considered in the fixed domain $Q$, but the functions $x$, $y$ and the parameter $\kappa$, defined by \eqref{Jun25a},
depend on $w$ and $\Lambda$.

\subsection{Fr\'{e}chet derivative}\label{Sect5a}

We consider the functionals
\[
F(\psi,w,\Lambda)=\frac{1}{\mathfrak{m}}\bigl(\partial_U^2+\kappa^2\partial_V^2\bigr)\psi
+\omega(\psi),
\]
and
\[
G(\psi,w,\Lambda)=\frac{1}{2\mathfrak{m}}\bigl(\kappa^2\psi_V^2
+\psi_U^2\bigr)+y-R.
\]
Our aim is
 to evaluate the Fr\'{e}chet derivatives of these functionals with respect to the variables $\psi$ and $w$. We denote them by
 ${\mathcal F}(\phi,v)={\mathcal F}[\psi,w,\Lambda](\phi,v)$ and ${\mathcal G}(\phi,v)={\mathcal G}[\psi,w,\Lambda](\phi,v)$. They are given by
\[
\partial_tF(\psi(U,V)+t\phi(U,V),w(U)+tv(U),\kappa(w(U)+tv(U),\Lambda))|_{t=0},
\]
and
\[
\partial_tG(\psi(U,V)+t\phi(U,V),w(U)+tv(U),\kappa(w(U)+tv(U),\Lambda))|_{t=0}.
\]
As the result we obtain
\begin{multline}\label{Jun29b}
\!{\mathcal F}(\phi,v,\Lambda)=\bigl(y_U^2+ \kappa^2y_V^2\bigr)^{-1}\bigl(\partial_U^2+\kappa^2\partial_V^2\bigr)\phi
+\omega'(\psi)\phi+2\kappa\kappa'(v)\bigl(y_U^2+ \kappa^2y_V^2\bigr)^{-1}\partial_V^2\psi\\
{}-{\mathfrak m}'\bigl(y_U^2+ \kappa^2y_V^2\bigr)^{-2}\bigl(\partial_U^2+\kappa^2\partial_V^2\bigr)\psi,
\end{multline}
where
\[
{\mathfrak m}'=2\bigl(Y_U(v)y_U+\kappa^2Y_V(v)y_V+\kappa'(v)\kappa y_V^2\bigr),
\]
and
\begin{align}\label{Jun29bz}
{\mathcal G}(\phi,v,\Lambda)={}&\frac{1}{\bigl(y_U^2+\kappa^2y_V^2\bigr)}\bigl(\kappa^2\psi_V\phi_V
+\kappa'(v)\kappa \psi_V^2\bigr)+Y\notag\\
&{}-\frac{Y_U(v)y_U+\kappa^2Y_V(v)y_V+\kappa'(v)\kappa y_V^2}{\bigl(y_U^2+\kappa^2y_V^2\bigr)^2}\kappa^2\psi_V^2.
\end{align}
Here we have used that $\psi(U,1)=1$ and hence $\psi_U=0$ for $V=1$.
A natural eigenvalue problem for the Fr\'{e}chet derivative in $(U,V)$ variables is the following
\begin{equation}\label{Okt18a}
\begin{aligned}
&{\mathcal F}(\phi,v,\Lambda)=0 \ftext{in} Q,\\
&{\mathcal G}(\phi,v,\Lambda)=-\mu(\psi_xX[v]+\psi_yY[v]) \ftext{for} V=1,\\
&\phi=0 \ftext{for} V=0 \ftext{and\, for} V=1.
\end{aligned}
\end{equation}
It will be shown that this problem is equivalent to a Steklov-type eigenvalue problem in the physical variables $(x,y)$, see \eqref{Sep7a}.

\begin{lemma} Let us introduce the variable $u$ by
\begin{equation}\label{A7a}
\phi=u+\psi_xX[v]+\psi_yY[v].
\end{equation}
Then
\begin{equation}\label{Sep16a}
{\mathcal F}(\phi,v,\Lambda)=\bigl(\Delta u+\omega'(\psi)u+\nabla(\Delta\psi+\omega(\psi))\cdot(X[v],Y[v])\bigr),
\end{equation}
where $\Delta$ and $\nabla$ are written in the variables $(x,y)$.
\end{lemma}
\begin{proof} Substituting \eqref{A7a} into \eqref{Jun29b}, we get
\[
{\mathcal F}(\phi,v,\Lambda)={\mathfrak m}^{-1}Lu+\omega'(\psi)u+A,
\]
where $L=\partial_U^2+\kappa^2\partial_V^2$ and
\[
A=\Delta \bigl(\psi_xX[v]+\psi_yY[v])+\omega'(\psi)(\psi_xX[v]+\psi_yY[v]\bigr)+\Delta'_0\psi,
\]
where
\[
\Delta'_0\psi=-\frac{{\mathfrak m}'}{{\mathfrak m}^2}L\psi+\frac{2\kappa\kappa'}{{\mathfrak m}}\psi_{VV}.
\]
We introduce the notation
\[
\Delta_t=\bigl(y_U^2+ \kappa^2y_V^2\bigr)^{-1}\bigl(\partial_U^2+\kappa^2\partial_V^2\bigr)
\]
to indicate that $\kappa_t$, $y_t$ and $x_t$ depend on $t$ through the function $w+tv$, which is included in the definition of the change of variables. Then by \eqref{Sep16aa}
\[
\Delta_t(\psi(x_t,y_t))=(\Delta\psi)(x_t,y_t),
\]
where $\Delta$ is the Laplacian $\partial_{x_t}^2+\partial_{y_t}^2$ in $(x_t,y_t)$ variables.
Differentiating this with respect to $t$ and evaluating the result at $t=0$, we obtain
\[
\Delta_0(\psi_xX[v]+\psi_yY[v])+\Delta'_0\psi=(\Delta\psi)_xX[v]+(\Delta\psi)_yY[v].
\]
This implies
\[
A=(\Delta\psi)_xX[v]+(\Delta\psi)_yY[v]+\omega'(\psi)(\psi_xX[v]+\psi_yY[v]),
\]
which proves \eqref{Sep16a}.
\end{proof}

Furthermore,
\begin{align*}
{\mathcal G}(\phi,v;\Lambda)={}&\frac{1}{y_U^2+\kappa^2y_V^2}\bigl(\kappa^2\psi_V(u+\psi_xX(v)+\psi_yY(v))_V
+\kappa'(v)\kappa \psi_V^2\bigr)+Y\\
&{}-\frac{Y_U(v)y_U+\kappa^2Y_V(v)y_V+\kappa'(v)\kappa y_V^2}{\bigl(y_U^2+\kappa^2y_V^2\bigr)^2}\kappa^2\psi_V^2.
\end{align*}
Since $\psi_U=0$ for $V=1$, we have
\[
(\psi_xX(v)+\psi_yY(v))_V=\psi_V(V_xX_V+V_yY_V)+(\psi_{xV}X(v)+\psi_{yV}Y(v))
\]
and using relation \eqref{Sep18a},
 we get
\begin{align*}
V_xX_V+V_yY_V&=\Bigl(-\frac{1}{\kappa}Y_U+\frac{\kappa'}{\kappa^2}y_U\Bigr)V_x+Y_VV_y=\boldsymbol\delta\Bigl(-\frac{1}{\kappa}Y_U+\frac{\kappa'}{\kappa^2}y_U\Bigr)y_U-\kappa\boldsymbol\delta Y_Vy_V\\
&=-\frac{\kappa'}{\kappa}\frac{y_U^2}{y_U^2+\kappa^2y_V^2}+\frac{y_UY_U+\kappa^2y_VY_V}{y_U^2+\kappa^2y_V^2},
\end{align*}
where we have used \eqref{Okt14aa} and \eqref{Okt9a}. Next, one can verify that
\[
\frac{\kappa'(v)\kappa \psi_V^2}{y_U^2+\kappa^2y_V^2}-\frac{\kappa'\kappa\psi_V^2y_U^2}{\bigl(y_U^2+\kappa^2y_V^2\bigr)^2}-\frac{\kappa'(v)\kappa^3 y_V^2\psi_V^2}{\bigl(y_U^2+\kappa^2y_V^2\bigr)^2}=0.
\]
Therefore,
\begin{equation*}
{\mathcal G}(\phi,v;\Lambda)=\frac{1}{y_U^2+\kappa^2y_V^2}\bigl(\kappa^2\psi_V(u_V+\psi_{xV}X(v)
+\psi_{yV}Y(v))\bigr)+Y.
\end{equation*}
Furthermore, using relation \eqref{Sep22a} and the fact that $\psi=1$ on $S$, we have
\[
\frac{1}{y_U^2+\kappa^2y_V^2}\bigl(\kappa^2\psi_V(\psi_{xV}X(v)+\psi_{yV}Y(v))\bigr)=\nabla_{x,y}\biggl(\frac{\psi_x^2+\psi_y^2}{2}\biggr)\cdot (X[v],Y[v]).
\]
Let $\mathbf{n}$ and $\boldsymbol\tau$ be the unit normal and tangent vectors respectively. We represent the vector $(X[v],Y[v])$ as
\begin{equation*}
(X[v],Y[v])=N\mathbf{n}+\theta\boldsymbol\tau,\quad N=\frac{\psi_xX+\psi_yY}{\sqrt{\psi_x^2+\psi_y^2}}.
\end{equation*}
Then
\[
\nabla_{x,y}\biggl(\frac{\psi_x^2+\psi_y^2}{2}\biggr)\cdot (X[v],Y[v])+Y[v]
=N\biggl[\partial_{\mathbf{n}}\biggl(\frac{\psi_x^2+\psi_y^2}{2}\biggr)+\mathbf{n}_y\biggr]+\theta\biggl[\partial_{\boldsymbol\tau}\biggl(\frac{\psi_x^2+\psi_y^2}{2}\biggr)+\boldsymbol\tau_y\biggr].
\]
Here we have used that $Y[v]=N\mathbf{n}_y+\theta\boldsymbol\tau_y$. Since $(\psi_x^2+\psi_y^2)/2+y=R$ on $S$, differentiating this identity with respect to $\boldsymbol\tau$, we obtain $\partial_{\boldsymbol\tau}\Bigl(\frac{\psi_x^2+\psi_y^2}{2}\Bigr)+\tau_y=0$. Thus
\begin{equation}\label{Sep22ba}
{\mathcal G}(\phi,v;\Lambda)=\nabla\psi\cdot\nabla u+N\biggl[\partial_{\mathbf{n}}\biggl(\frac{\psi_x^2+\psi_y^2}{2}\biggr)+\mathbf{n}_y\biggr].
\end{equation}
By using that $\phi(U,1)=0$, we obtain the following connection between $u$ and $v$
\begin{equation*}
\psi_xX[v]+\psi_yY[v]=-u \ftext{for} V=1,
\end{equation*}
which implies
\[
N=-\frac{u}{\psi_\mathbf{n}}.
\]
Denote
\begin{equation}\label{Sep24a}
\boldsymbol\rho=\frac{1}{\psi_\mathbf{n}}\biggl[\partial_\mathbf{n}\biggl(\frac{\psi_x^2+\psi_y^2}{2}\biggr)+\mathbf{n}_y\biggr]=\frac{\psi_{\mathbf{n}\mathbf{n}}\psi_\mathbf{n}+\mathbf{n}_y}{\psi_\mathbf{n}}.
\end{equation}
Then \eqref{Sep22ba} takes the form
\begin{equation}\label{Sep22bb}
{\mathcal G}(\phi,v;\Lambda)=\partial_{\mathbf{n}}\psi\,\partial_{\mathbf{n}} u-\boldsymbol\rho u.
\end{equation}

This allows us to define the function $u$ inside $Q$ as the even, $2$-periodic solution to the problem
\begin{equation*}
\begin{aligned}
&{\mathcal F}(u,v)=0,\\
&u=-\psi_xX-\psi_yY \ftext{for} V=1,\\
&u(U,0)=0.
\end{aligned}
\end{equation*}
The right-hand side of the problem depends on $v$. Therefore the solution $u$ depends on $v$ also. We denote this dependence and consider the Fr\'{e}chet derivative
 as $u[v]$, and the expression \eqref{Sep22bb} defines
a linear operator acting on the functions $v$. Moreover
\begin{equation*}
C^{1,\alpha}\ni v\to {\mathcal G}(u,v)\in C^{0,\alpha}.
\end{equation*}

Thus, the Fr\'{e}chet derivative at the element $(\psi,w,\Lambda)$ satisfying \eqref{K2a} is the following
\begin{equation}\label{Sep7a}
\begin{aligned}
&{\mathcal F}(\phi,v;\Lambda)=\Delta u
+\omega'(\psi)u, \ftext{in} D,\\
&{\mathcal G}(\phi,v;\Lambda)=\nabla\psi\cdot\nabla u-\boldsymbol\rho u \ftext{on} S,\\
&u=0 \ftext{for} y=0,
\end{aligned}
\end{equation}
and
\begin{equation}\label{Set23a}
\psi_xX[v]+\psi_yY[v]=-u \ftext{for} V=1.
\end{equation}
The first problem depends only on $u$ and the second one serves for finding $v$. We will discuss in the next subsection how to find $v$.

\begin{remark} Consider the case when the free boundary is given by\/ $y=\eta(x)$. Let us evaluate the function\/ $\boldsymbol\rho$. We have
\begin{equation*}
\partial_{\mathbf{n}}=\frac{\psi_x}{\psi_y\sqrt{\psi_x^2+\psi_y^2}}(\psi_y\partial_x-\psi_x\partial_y)
+\frac{\sqrt{\psi_x^2+\psi_y^2}}{\psi_y}\partial_y.
\end{equation*}
Using the Bernoulli equation and the relation\/ $\eta'(x)=-\psi_x/\psi_y$, we get
\begin{equation*}
\partial_\mathbf{n}\biggl(\frac{\psi_x^2+\psi_y^2}{2}\biggr)
=\frac{\sqrt{\psi_x^2+\psi_y^2}}{\psi_y}(\psi_x\psi_{xy}+\psi_y\psi_{yy})+
\frac{\psi_x^2}{\psi_y\sqrt{\psi_x^2+\psi_y^2}}.
\end{equation*}
Therefore
\begin{equation*}
\begin{aligned}
\boldsymbol\rho&=\frac{1}{\psi_\mathbf{n}}\Biggl[\frac{\sqrt{\psi_x^2+\psi_y^2}}{\psi_y}(\psi_x\psi_{xy}+\psi_y\psi_{yy})+
\frac{\psi_x^2}{\psi_y\sqrt{\psi_x^2+\psi_y^2}}
+\frac{\psi_y}{\sqrt{\psi_x^2+\psi_y^2}}\Biggr]\\
&=\frac{\psi_x\psi_{xy}+\psi_y\psi_{yy}+1}{\psi_y}.
\end{aligned}
\end{equation*}
This formula coincides with a similar formula for the function\/ $\boldsymbol\rho$ in the case\/ $y=\eta(x)$, see~\cite{Koz1a}.

This calculation shows that if $(x_0,y_0,t_0)$ is an overhanging point on the bifurcation branch, then
\[
\psi_{xy}\psi_x+1=0 \ftext{when} (x,y,t)=(x_0,y_0,t_0).
\]
However, this can be obtained by differentiating the Bernoulli equation at the overhanging point.
\end{remark}

We note that the eigenvalue problem \eqref{Okt18a} is equivalent to the following Steklov-type eigenvalue problem
\begin{equation*}
\begin{aligned}
&\Delta u
+\omega'(\psi)u=0 \ftext{in} D,\\
&\nabla\psi\cdot\nabla u-\boldsymbol\rho u=\mu u \ftext{on} S,\\
&u=0 \ftext{for} y=0.
\end{aligned}
\end{equation*}

\subsection{Solvability of the equation (\ref{Set23a})}\label{Sept5a}

Using \eqref{Okt14b}, equation \eqref{Set23a} can be written as
\begin{equation}\label{Sep12a}
\psi_x\Bigl({\widehat X}-\frac{\kappa'}{\kappa}x_V\Bigr)+\psi_y \Bigl({\widehat Y}-\frac{\kappa'}{\kappa}y_V\Bigr)=-u \ftext{for} V=1
\end{equation}
or
\begin{equation}\label{Sep12az}
\psi_x{\widehat X}+\psi_y {\widehat Y}=-u+\frac{\kappa'}{\kappa^2}(-\psi_xy_U+\psi_yx_U) \ftext{for} V=1.
\end{equation}

We define the unit normal to $S$ by
\[
n=\frac{(-y_U,x_U)}{\sqrt{x_U^2+y_U^2}} \ftext{and\,} \psi_n=\nabla\psi\cdot n.
\]
Both signs of $\psi_n$ are possible, but the sign remains constant if $|\psi_n|>0$ and $\psi$ and $S$ are changed continuously.

Applying the formulas for the unit normal to a curve, we get
\begin{equation}\label{Sep15az}
\frac{(\psi_x,\psi_y)}{\psi_n}=\frac{(-y_U,x_U)}{\sqrt{x_U^2+y_U^2}} \ftext{on} S.
\end{equation}
Therefore, relation \eqref{Sep12a} can be written as
\begin{equation*}
-y_U\widehat{X}+x_U \widehat{Y}=\Bigl(-u+\frac{\kappa'}{\kappa^2}(-\psi_xy_U+\psi_yx_U)\Bigr)
\frac{\sqrt{x_U^2+y_U^2}}{\psi_n} \ftext{for} V=1.
\end{equation*}
Here we use results from Appendix~\ref{App1}. Using \eqref{Sep15az}, we get
\begin{equation}\label{Okt3a}
\frac{-y_U\widehat{X}+x_U \widehat{Y}}{x_U^2+y_U^2}=
\frac{-u}{\psi_n\sqrt{x_U^2+y_U^2}}+\frac{\kappa'}{\kappa^2} \ftext{for} V=1.
\end{equation}
 Let us introduce two analytic functions:
(i) $\widehat{X}+i\widehat{Y}$, which belongs to ${\mathcal A}_0$;
and
\[
\mbox{(ii)}\;\;(x_U+iy_U)^{-1}=\frac{x_U-iy_U}{x_U^2+y_U^2},
\]
which lies in ${\mathcal A}_\sharp$. Here, we have used the spaces ${\mathcal A}_0$ and ${\mathcal A}_\sharp$ introduced in Appendix~\ref{App1}.
According to Remark~\ref{RN10a}, the real/imaginary part of the just introduced functions can be extended to all $\R$ as even/odd, $2$-periodic functions with respect to $U$.

 Consequently, the relation \eqref{Okt3a} can be written as
\begin{equation*}
\Im (x_U+iy_U)^{-1}\bigl(\widehat{X}+i\widehat{Y}\bigr)|_{V=1}
=-\frac{u(U,1)}{\psi_n\sqrt{x_U^2(U,1)+y_U^2(U,1)}}+\frac{\kappa'}{\kappa^2}:=f(U).
\end{equation*}
To apply Proposition~\ref{POkt3a} to $f$, we must verify the solvability condition $\int_0^1 f(U)\,\D U=0$:
\begin{equation}\label{Sep29ba}
\int_0^1\frac{u(U,1)}{\psi_n\sqrt{x_U^2+y_U^2}}\,\D U=\frac{\kappa'}{\kappa^2}=
-\frac{v_0}{\kappa w_0},
\end{equation}
which is equivalent to
\begin{equation}\label{Okt1cb}
v_0=-\kappa w_0\int_0^1\frac{u\,\D U}{\psi_n\sqrt{x_U^2+y_U^2}}.
\end{equation}
Then the function $\zeta=f$
satisfies \eqref{Sep20aa}. Therefore there exists a unique $F=\xi+i\zeta\in {\mathcal A}_0$ such that $\Im F|_{V=1}=f$ and according to Proposition~\ref{POkt3a}
\begin{equation}\label{Okt14c}
(x_U+iy_U)^{-1}\bigl(\widehat{X}+i\widehat{Y}\bigr)=F.
\end{equation}
Hence
\begin{equation}\label{Okt14ca}
\widehat{Y}[v](U,1)=\Im (x_U+iy_U)F=x_U\zeta+y_U\xi \ftext{for} V=1.
\end{equation}
Now the function $v$ is defined by
\begin{equation}\label{Okt1cc}
v(U)=Y[v](U,1)=\widehat{Y}[v](U,1)+\frac{v_0}{w_0}y_V(U,1).
\end{equation}

\begin{proposition}\label{POkt23a} Let\/ $\psi\in C^{k+1,\alpha}_{2,e}(\overline{Q})$, $w\in C^{k+1,\alpha}_{2,e}(\R)$, $k=1,2,\ldots$, $\alpha\in (0,1)$ and let\/ \eqref{A3aa}, \eqref{A3ac} be satisfied. Then the operator
\begin{equation}\label{Okt23aa}
C^{k,\alpha}_{2,e}(\R)\ni v\to \psi_x X[v]+\psi_y Y[v]|_{V=1}\in C^{k,\alpha}_{2,e}(\R)
\end{equation}
is an isomorphism.

\end{proposition}
\begin{proof}
Due to the assumption on the function $w$ and Proposition~\ref{POkt14a}, the functions $x[w]$ and $y[w]$ belong to $C^{k+1,\alpha}$. Applying local estimates for solutions to \eqref{Sept13aa} and \eqref{Sep13a}, we obtain that
$\widehat{X}$ and $\widehat{Y}$ belong to $C^{k,\alpha}$ and can be extended to $\R$ as $2$-periodic odd/even functions (see Remark~\ref{RN10a}).
One can verify directly that if $v\in C^{k,\alpha}_{2,e}(\R)$ then
\[
\psi_x{\widehat X}+\psi_y {\widehat Y}|_{V=1}\in C^{k,\alpha}_{2,e}(\R)
\]
 and this operator is linear and continuous.

Furthermore, by extending the functions in the relations \eqref{Okt3a}, \eqref{Okt14c}, \eqref{Okt14ca} and \eqref{Okt1cc} to the entire $\R$ as even/odd, $2$-periodic with respect to $U$, we see that these relations are true for $U\in\R$. Therefore the formulas \eqref{Okt1cb}, \eqref{Okt14ca} and \eqref{Okt1cc} give a solution to the equation \eqref{Sep12az} for any $u\in \smash[b]{C^{k,\alpha}_{2,e}}(\R)$.
To prove the injectivity, we assume that $u=0$. Then by \eqref{Sep29ba} $v_0=0$ and hence $f=0$. This implies $F=0$ and $\widehat{Y}=0$. Now, by \eqref{Okt1cc} $v=0$.
This implies that the mapping \eqref{Okt23aa} is an isomorphism.
\end{proof}

\subsection{Laminar flows}\label{SectOkt15a}

Let
\[
D=\{(x,y)\,:\,x\in\R,\;\;y\in (0,d)\}.
\]
Then our change of variables between $Q$ and $D$ is given by
\begin{equation*}
x=\frac{\Lambda}{2}U \ftext{and\,} y=dV,
\end{equation*}
with
\[
\kappa=\frac{\Lambda}{2d},
\]
if we consider $\Lambda$-periodic, even functions on $D$ and $2$-periodic, even functions on $Q$.

The vector $(\Phi(V),w,\Lambda)$, where $w=d$, is a laminar solution to the problem \eqref{Okt17a} if
it satisfies
\begin{equation*}
\begin{aligned}
&d^{-2}\partial_V^2\Phi
+\omega(\Phi)=0 \ftext{in} Q,\\
&\frac{1}{2d^2}\Phi_V^2
+d-R=0 \ftext{for} V=1,\\
&\Phi(0)=0,\\
&\Phi(1)=1.
\end{aligned}
\end{equation*}
This implies that $\Psi(y)=\Phi(y/d)$ and $d$ solve the problem
\begin{equation}\label{N22a}
\begin{aligned}
&\Psi''(y)+\omega(\Psi(y))=0 \ftext{in} (0,d),\\
&\Psi(0)=0,\;\;\Psi(d)=1,\\
&\frac{1}{2}\Psi'^2(d)+d=R.
\end{aligned}
\end{equation}
A study of the solvability of these equations and a description of the corresponding solutions in the case of a Lipschitz vorticity function $\omega$ can be found in~\cite{KN11} and~\cite{KN14}, see also~\cite{WW} and~\cite{Var23}.
Here we list some results that are useful for our exposition, assuming that $\omega$ is a real-analytic function.

 All solutions to $\Psi''(y)+\omega(\Psi(y))=0$ can be parameterized by the Cauchy data $\Psi(0)=0$ and $\Psi'(0)=s$, $s\in\R$. Each solution is defined on a certain interval. We denote by $(a(s),b(s))$ the maximal interval of existence of this solution. In the case of a Lipschitz function $\omega$, we have $a(s)=-\infty$ and $b(s)=+\infty$. We denote this solution by
 $\Psi(y;s)$. Then, we need only to find $s$ and $d\in (0,b(s))$ satisfying the relations $\Psi(d)=1$ and
 \[
\frac{1}{2}\bigl(s^2-2\Omega(1)+2d\bigr)=R,
 \]
 where
\[
\Omega(z)=\int_0^z\omega(z')\,\D z'.
\]
There always exist solutions that are monotone on the interval $[0,d]$.
 Let $R_c$ be the minimum of the function
\[
{\mathcal R}(s)=\frac{1}{2}\bigl(s^2-2\Omega(1)+2d(s)\bigr),
\]
where
\[
d(s)=\int_0^1\frac{\D s'}{\sqrt{s^2-2\Omega(s')}}.
\]
These quantities are well defined for
\[
s>s_0:=\max_{z\in [0,1]}\sqrt{2\Omega(z)}.
\]
As was noted in \cite{KN11}, there are the following
three options describing the case $s=s_0$:

(i) Either $\max_{0\leq z\leq 1}\omega(z)$ is attained at an inner point of $[0,1]$ or the maximum is attained at one
of the end-points (or at both), and in the latter case, one (or both) of the following conditions
holds:
\begin{align*}
&\omega(1)= 0 \ftext{when} \Omega(1)>\Omega(z), \ftext{for} z\in [0,1),
\\[0.5mm]
&\omega(0)= 0 \ftext{when} \Omega(0)>\Omega(z), \ftext{for} z\in (0,1].
\end{align*}

(ii) The function $\Omega(z)$ attains its maximum only at the interval's left end-point, in which case
\[
 \Omega(0)>\Omega(z), \ftext{for} z\in (0,1] \ftext{and\,} \omega(0)<0.
 \]

(iii) The function $\Omega(z)$ attains its maximum when $z = 1$, that is, $\Omega(1)>\Omega(z)$ for $z\in [0,1)$, and
$\omega(0) > 0$.

We will assume that
\begin{equation}\label{N1a}
\Psi'(d)\neq 0.
\end{equation}
Then the existence of a strictly monotonic solution satisfying \eqref{N1a} is equivalent to $s>s_0$ in cases (i) and (iii), and to $s\geq s_0$ in case (ii). Moreover, $d(s)\to d_0$ as $s\to s_0$, where
$d_0=\infty$ in the case (i) and $d_0=d(s_0)$ in the cases (ii) and (iii). The function $d=d(s)$ is strictly decreasing on the interval $(s_0,\infty)$ and the function ${\mathcal R}(s)$ can be written as
\begin{equation*}
{\mathcal R}(s)=\widehat{R}(d):=\frac{1}{2}\bigl(s(d)^2-2\Omega(1)+2d\bigr).
\end{equation*}

 The function ${\mathcal R}$ is convex (see~\cite{KN11}) and its minimum is attained at $s_c>s_0$. For the solvability of the problem, the necessary
requirement is $R\geq R_c:={\mathcal R}(s_c)$. If the inequality
$R > R_c$ holds, then there exists at least one laminar solution $(\Psi, d)$ corresponding
to $R$. This solution is given by the formula
\begin{equation}\label{Sep29a}
y=\int_0^{\Psi}\frac{\D s'}{\sqrt{s^2-2\Omega(s')}}, \ftext{where $s$ is a root of the equation ${\mathcal R}(s)=R$.}
\end{equation}
It satisfies $\Psi'(y)>0$ on $[0,d]$.

\begin{figure}[t!]
\centering\vspace{1.25mm}
\includegraphics[width=54mm]{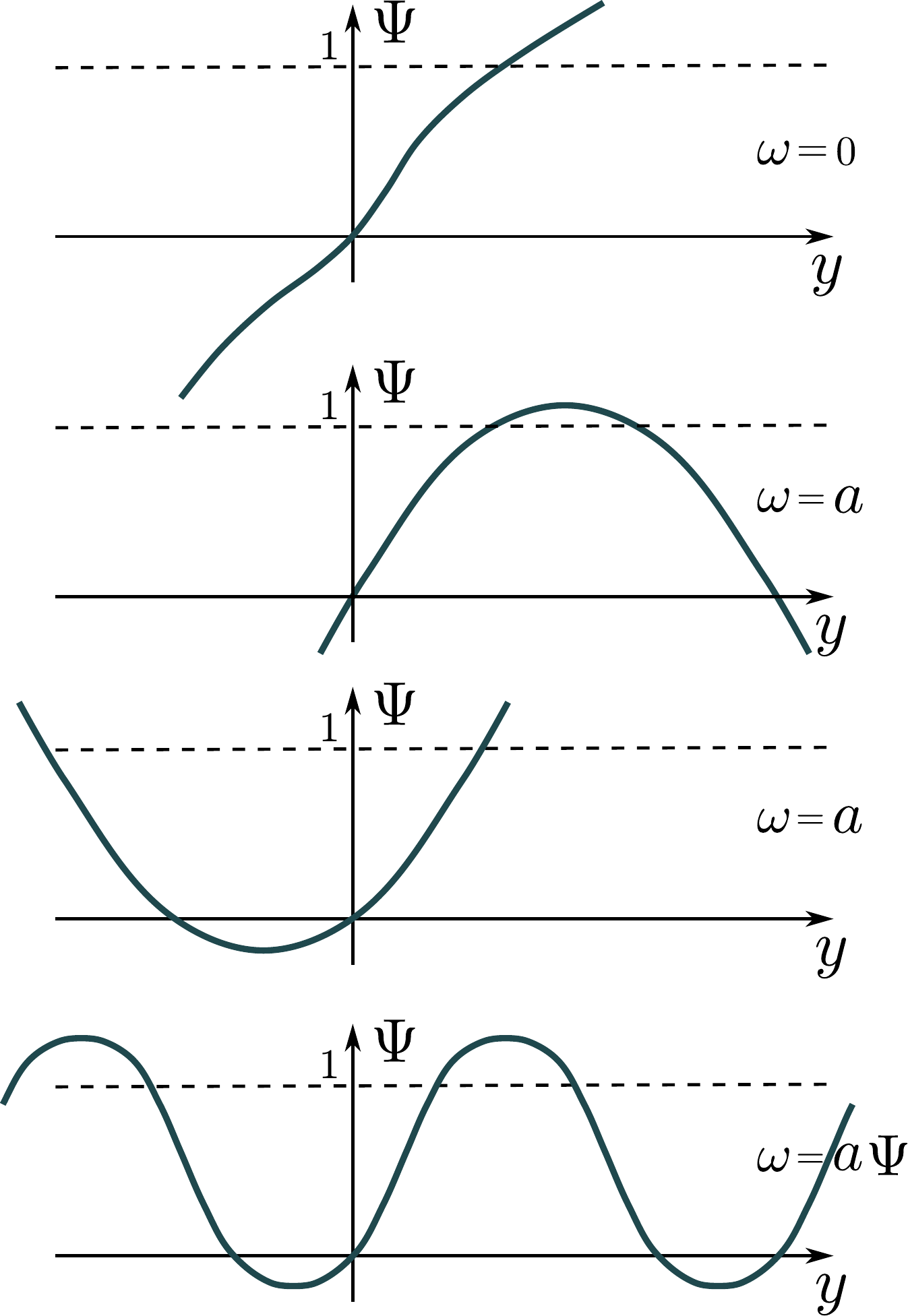}\vspace{-1mm}
 \caption{Four types of laminar solutions.}
\label{fig:2}
\end{figure}

Let us describe other solutions to \eqref{N22a}, for which $\Psi'(y)$ may change sign on $[0,d]$. Such solutions were described in~\cite{KN11} and~\cite{KN14} in the case of a Lipschitz function $\omega$. Here we extend this description to any analytic function. These solutions can be obtained from the monotone solutions just constructed.
Consider the following cases:

(i) If the function $\Psi(y;s)$ is strongly monotone on $(a(s),b(s))$, then there are no other solutions except \eqref{Sep29a}.

(ii) Assume that the function $\Psi(y;s)$ has one maximum on $(a(s),b(s))$. Then the solution is symmetric with respect to the vertical line drawn through the maximum. If we denote by $d_+(s)>d(s)$ the root of the equation $\Psi(y;s)=1$, then we obtain a non-monotone solution on the interval $(0,d_+(s))$ with $R=\frac{1}{2}\bigl(s^2-2\Omega(1)+2d_+(s)\bigr)$.

(iii) Assume that the function $\Psi(y;s)$ has exactly one minimum on $(a(s),b(s))$. Then the solution is symmetric with respect to the vertical line drawn through the minimum. If we denote by $\hat{d}(s)$ the negative root of the equation $\Psi(y;s)=0$ (which exists due to the existence of the minimum), then we obtain a non-monotone solution $\widehat{\Psi}(y)=\Psi(y+\hat{d}(s);s)$ on the interval $(0,d_-(s))$, where $d_-(s)=d(s)-\hat{d}(s)$ with $R=\frac{1}{2}\bigl(s^2-2\Omega(1)+2d_-(s)\bigr)$.

(iv) Assume that the function $\Psi(y;s)$ has several local maxima and minima on the interval $(a(s),b(s))$. Since the solution is symmetric with respect to the vertical line drawn through every maximum and minimum, the function is periodic and hence defined on $(-\infty,\infty)$. This leads to the existence of infinitely many new non-monotone solutions to (\ref{N22a}). If we denote by $\hat{d}(s)<0$ the root of the equation $\Psi(y;s)=0$, then we obtain non-monotone solutions to (\ref{Sep29a}).

All these situations are possible even in the simplest cases: $\omega=0$,  $\omega$ is constant and $\omega$ is a linear function, see Fig.~\ref{fig:2}.

\subsection{Dispersion equation}\label{SectOkt26a}

In order to evaluate the Fr\'{e}chet derivative at the laminar solution $(\Phi(V),w,\Lambda)$, we note that
\[
y_U=0,\quad y_V=d,\quad w=d
\]
and
\[
X[v]=\widehat{X}[v],~~ Y[v]=\widehat{Y}[v] \ftext{when} v_0=0.
\]
Now, according to \eqref{Sep7a} we have
\begin{equation}\label{Jul6bb}
{\mathcal F}(\phi,v;\Lambda)=\Bigl(\frac{4}{\Lambda^2}\partial_U^2+\frac{1}{d^2}\partial_V^2\Bigr)u+\omega'(\Psi)u
=\bigl(\partial_x^2+\partial_y^2\bigr)u+\omega'(\Psi)u,
\end{equation}
where $\phi=u+\Psi_y\widehat{Y}[v]$. In particular, it holds that
\begin{equation}\label{Sep28aa}
u+\Psi_y v=0 \ftext{for} V=1.
\end{equation}
 According to \eqref{Sep24a}, the coefficient $\boldsymbol\rho$ is given by
\begin{equation}\label{Jul6ba}
\boldsymbol\rho=\frac{\Psi_y\Psi_{yy}+1}{\Psi_y},
\end{equation}
and hence
\begin{equation}\label{Jul6bbz}
{\mathcal G}(\phi,v)=\Psi_yu_y-\boldsymbol\rho\,u \ftext{for} y=d.
\end{equation}
We must also impose the relations: $u=0$ for $y=0$ and \eqref{Sep28aa}.
Therefore, the kernel of the Fr\'{e}chet derivative in $(x,y)$ variables at the laminar flow is described by the problem
\begin{equation*}
\begin{aligned}
&\bigl(\partial_x^2+\partial_y^2\bigr)u+\omega'(\Psi)u=0 \ftext{in} D,\\
&\Psi_yu_y-\frac{\Psi_y\Psi_{yy}+1}{\Psi_y}u=0 \ftext{for} y=d,\\
&u=0 \ftext{for} y=0
\end{aligned}
\end{equation*}
for the component $u$ and by \eqref{Sep28aa} for the function $v$.
We are looking for solutions to the problem in the form
\begin{equation*}
u(x,y)=\hat{u}(y)\cos\tau x.
\end{equation*}
Then, the function $\hat{u}$ must satisfy
\begin{equation}\label{Jul8a}
\begin{aligned}
&(\partial_y^2-\tau^2)\hat{u}+\omega'(\Psi)\hat{u}=0 \ftext{in} (0,d),\\
&\Psi_y\hat{u}_y-\frac{\Psi_y\Psi_{yy}+1}{\Psi_y}\hat{u}=0 \ftext{for} y=d,\\
&\hat{u}=0 \ftext{for} y=0.
\end{aligned}
\end{equation}
In order to write the solvability condition for this problem, we introduce the function $h=h(y;\tau)$ as the solution to
\begin{equation}\label{Jul6bc}
\begin{aligned}
&\bigl(\partial_y^2-\tau^2\bigr)h+\omega'(\Psi)h=0 \ftext{in} (0,d),\\
&h=1 \ftext{for} y=d,\\
&h=0 \ftext{for} y=0.
\end{aligned}
\end{equation}
If $\mu_1<\mu_2<\cdots$ are the eigenvalues of the following Dirichlet eigenvalue problem
\begin{equation*}
\begin{aligned}
&\hat{h}''+\omega'(\Psi)\hat{h}+\mu \hat{h}=0 \ftext{on} (0,d),\\
&\hat{h}=0 \ftext{for} y=d,\\
&\hat{h}=0 \ftext{for} y=0,
\end{aligned}
\end{equation*}
then the problem \eqref{Jul6bc} is uniquely solvable if $-\tau^2\neq \mu_j$, $j=1,2,\ldots$.
Now, the existence of a nontrivial solution to \eqref{Jul8a} is equivalent to the existence of a positive root to the equation
\begin{equation}\label{Jul9a}
\sigma(\tau):=\Psi_y(d)h_y(d;\tau)-\frac{\Psi_y(d)\Psi_{yy}(d)+1}{\Psi_y(d)}=0.
\end{equation}
This is the dispersion equation that guarantees the solvability of the problem \eqref{Jul8a}. Moreover, it coincides with the dispersion equation (11) in~\cite{KN14}.
The corresponding one-dimensional kernel of the problem \eqref{Jul8a} is generated by the function $h$, i.e. $\widehat{u}(y)=c\,h(y)$.

\smallskip

 \textbf{Assumption (A).} We assume that $\sigma(0)\neq 0$ and the dispersion equation \eqref{Jul9a} has at least one positive root, say $\tau_*$, such that
none of the values $k\tau_*$ ($k=2,3,\ldots$) is a root of \eqref{Jul9a}.

\smallskip

In Section 3 of~\cite{KN14}, the conditions that guarantee the fulfillment of this assumption are presented.
Here, we formulate some assertions, which are important for the forthcoming exposition.

The following lemma follows from Lemmas 1.1 and 3.2 in~\cite{KN14}.

\begin{lemma}\label{LN26a} (i) On every interval of the positive half-line\/ \mbox{$\tau > 0$} where\/ $\sigma(\tau)$ is defined, its
derivative does not vanish and its sign is the same as that of $\Psi'(d)$, thus, $\sigma(\tau)$ is strictly
monotonic there. Moreover, all positive roots of the dispersion equation \eqref{Jul9a} are
simple.

(ii) Let the operator $-d_y^2 -\omega'(\Psi)$ considered on $(0,d)$ have $-\tau_0^2$ as a nonzero Dirichlet
eigenvalue. Then the following asymptotic formula holds:
\[
\sigma(\tau) =\frac{-\Psi'(d)\widehat{\gamma}'_0(d)^2}{2\tau_0(\tau-\tau_0)} + O(1) \ftext{as} \tau\to\tau_0.
\]
Here, $\widehat{\gamma}(y)$ is the corresponding eigenfunction normalized in $L^2(0, d)$.

(iii) If $(\Psi,d)$ is a monotone  solution of \eqref{N22a}, given by \eqref{Sep29a} with certain $s=s_*$, then  $\mu_1>0$ and
\begin{equation*}
\sigma(0)=-\frac{{\mathcal R}'(s_*)}{\Psi_y(d)d'(s_*)}=-\frac{\widehat{R}'(d)}{\Psi_y(d)}.
\end{equation*}
In this case $\sigma(0)= 0$ for $s= s_c$, $\sigma(0)> 0$ if $s_*>s_c$ (supercritical laminar flow) and $\sigma(0)< 0$ if $s_*<s_c$ (subcritical laminar flow).
\end{lemma}

\begin{figure}[t!]
\centering\vspace{1.25mm}
\includegraphics[width=55mm]{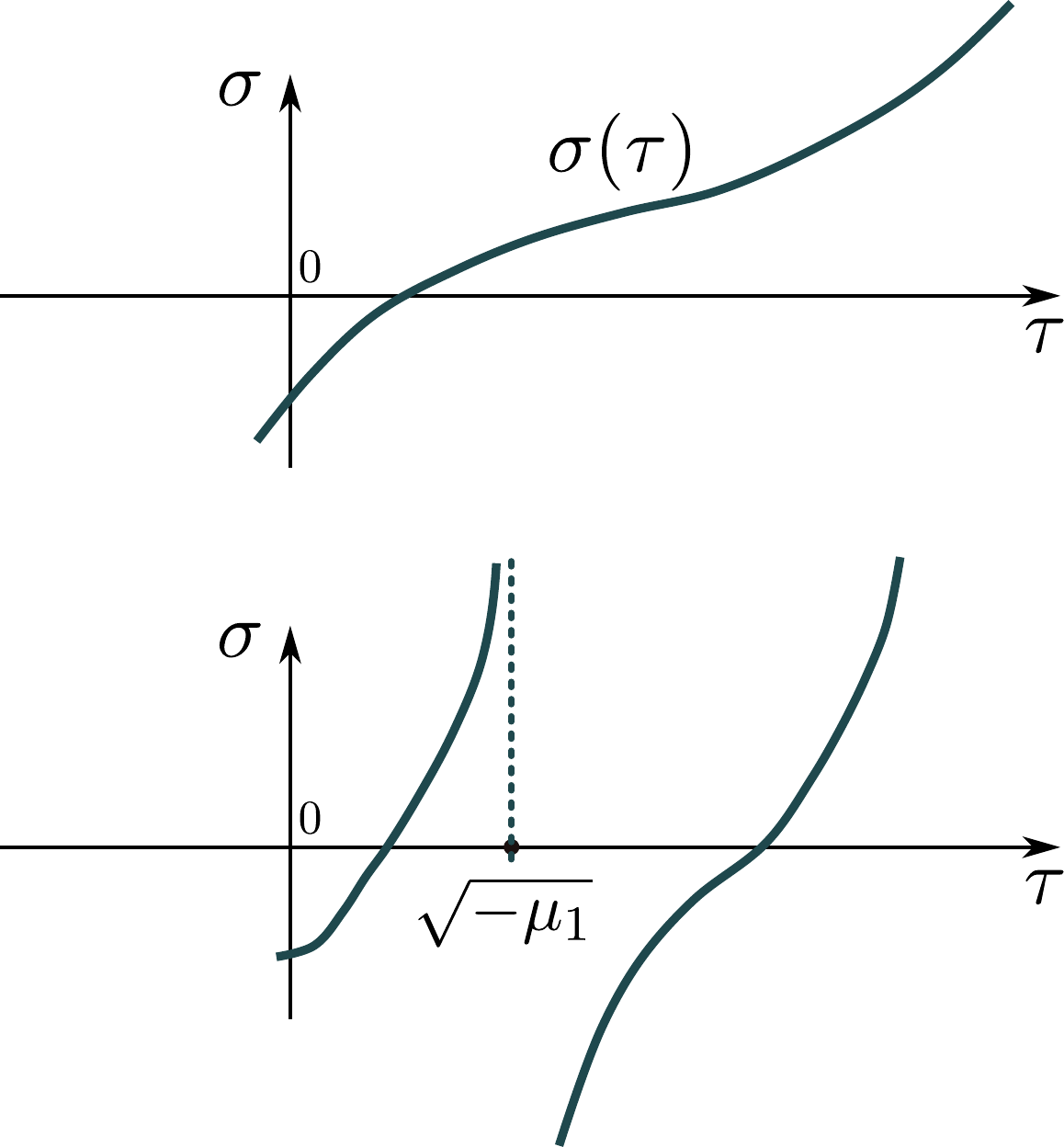}\vspace{-1mm}
 \caption{The dispersion function $\sigma$ and its roots in the case $\Psi_y(d)>0$.}
\label{fig:3}
\end{figure}

In the next lemma we describe all positive roots of the dispersion equation, see Fig.~\ref{fig:3}.
It follows from the previous lemma, see also Lemma 3.3 in~\cite{KN14}.

\begin{lemma}\label{LA19a}
(I) The largest root: In this case, \textbf{Assumption (A)} does not need to be verified:

\smallskip

(i) Assume $\mu_1>0$ and $\sigma(0) < 0$ in the case
$\Psi'(d) > 0$ and $\sigma(0) > 0$ in the case $\Psi'(d) < 0$. Then there exists exactly one simple, positive root and this root satisfies \textbf{Assumption (A)};

\smallskip

(ii) Let $\mu_1\leq 0$. Then there exists exactly one simple root of the dispersion equation \eqref{Jul9a} in the interval $(\sqrt{-\mu_1},\infty)$ and this root satisfies \textbf{Assumption (A)};

In both cases $(\Psi'(d)\lessgtr 0)$ the function $h(y; \tau ) > 0$
for $y \in (0, d]$. The root of the dispersion equation described in (i) and (ii) is the only
root for which the function $h$ is positive on $(0, d]$.

\smallskip

(II) Other roots: All other roots of the dispersion equation are characterized as follows:

\smallskip

(iii) Let $\mu_k<0$ and $\mu_{k+1}>0$ for a certain $k\geq 1$. Then there exist roots of \eqref{Jul9a} on the interval $(0,\sqrt{-\mu_{k}})$ if $\sigma(0)<0$ when $\Psi'(d)>0$ (or if $\sigma(0)>0$ when $\Psi'(d)<0$), as well as on each of the intervals $(\sqrt{-\mu_{j+1}},\sqrt{-\mu_{j}})$ for $j=1,\ldots,k-1$.

\smallskip

(iv) Let $\mu_k<0$ and $\mu_{k+1}=0$ for a certain $k>1$. Then there exist roots of \eqref{Jul9a} on each of the intervals $(\sqrt{-\mu_{j+1}},\sqrt{-\mu_{j}})$ for $j=1,\ldots,k$.

In both cases (iii) and (iv) \textbf{Assumption (A)} must be verified.
\end{lemma}

\medskip
Let $(\Psi_*(y),d_*)$ be a laminar flow in $(x,y)$ variables and let $\tau_*$ be a positive root of the dispersion equation \eqref{Jul9a} and let $h(y;\tau_*)$ be the function defined by
\eqref{Jul6bc} with $\tau=\tau_*$. Then the same $h$ is the solution to \eqref{Jul8a}, normalized by $h(d_*;\tau_*)=1$.

Let us find the kernel of the Fr\'{e}chet derivative in the $(U,V)$ variables. In this case we must use the variables $\phi$ and $v$. We assume that
\begin{equation}\label{N25b}
v(U)=v_1\cos(\pi U),\quad v_1\neq 0
\end{equation}
then, according to \eqref{Sep28aa},
\begin{equation}\label{N25ab}
u=-v_1\Psi_{*y}(d_*)h(y;\tau_*)\cos(\tau x),\quad\Lambda=\frac{2\pi}{\tau}.
\end{equation}
Using \eqref{Sep28b} and \eqref{Sep28ba} together with $v_0=0$, we have $Y=\widehat{Y}$, $X=\widehat{X}$ and
\begin{align*}
&\widehat{Y}(U,V)=v_1\frac{\sinh(\pi V/\kappa)}{\sinh(\pi /\kappa)}\cos(\pi U),
\\[0.5mm]
&\widehat{X}(U,V)=v_1\frac{\cosh(\pi V/\kappa)}{\sinh(\pi/\kappa)}\sin(\pi U).
\end{align*}

Since $\phi=0$ for $V=0$ and $V=1$, we obtain
\[
\phi(U,V)=c\,h(d_*V;\tau_*)\cos\pi U+v_1\Psi_{*y}(d_*V)\widehat{Y}(U,V),
\]
where $c+v_1\Psi_{*y}(d_*)=0$. Therefore
\begin{equation}\label{N25a}
\phi(U,V)=v_1\gamma(V)\cos\pi U,
\end{equation}
where
\begin{equation}\label{24ab}
\gamma(V)=-\Psi_{*y}(d_*)h(d_*V;\tau_*)+\Psi_{*y}(d_*V)
\frac{\sinh\Bigl(\frac{\pi V}{\kappa_*}\Bigr)}{\sinh\Bigl(\frac{\pi }{\kappa_*}\Bigr)}.
\end{equation}
The corresponding period is
\begin{equation*}
\Lambda_*=\frac{2\pi}{\tau_*}.
\end{equation*}

In what follows, we shall denote the functions defined by \eqref{N25b}, \eqref{N25ab}, \eqref{N25a} and \eqref{Jul6ba} by $v_*$, $u_*$ and $\phi_*$ and $\boldsymbol\rho_*$ respectively. In particular, we have
\begin{equation*}
\phi_*=u_*+\Psi_{*y}(y)\,Y[v_*].
\end{equation*}

\section{Operator form of the problem (\ref{K2a}) and the main result}\label{Sect7a}

We parameterize the boundary curve $S$ in the problem \eqref{K2a} as \eqref{Nov12a}, i.e.
\begin{equation}\label{Jul28a}
x=x[w](U,1) \ftext{and\,} y=y[w](U,1)=w.
\end{equation}
Thus this parametrization depends on a $2$-periodic, even function $w$ and the period $\Lambda$. The parameter $\kappa$ in \eqref{M29a} and \eqref{M29aa} is given by \eqref{Jun25a}. Due to the assumption \eqref{A3aa}, $\kappa>0$ and the curve \eqref{Jul28a} is simple (see Proposition~\ref{POkt26a}).

In order to introduce an operator formulation, we need function spaces. Let $C^{k,\alpha}_{2,e}(\R)$, $k=0,1,\ldots$, and $\alpha\in (0,1)$, be the set of $2$-periodic, even functions $w$ on $\R$ that belong to $C^{k,\alpha}$ on every bounded, closed interval in $\R$. The space $C^{k,\alpha}_{2,e,0}(\overline{Q})$ consists of $2$-periodic, even functions $\phi$ defined on $Q$ that vanish for $V=0$ and belong to $C^{k,\alpha}([a,b]\times [0,1])$ for all $a<b$. The norms in these spaces are defined by $\|w\|_{C^{k,\alpha}([-1,1])}$ and $\|\phi\|_{C^{k,\alpha}(\overline{Q_2})}$ respectively. Here,
\begin{equation*}
Q_2=\{(U,V)\in Q\;:\;U\in (-1,1)\}.
\end{equation*}

Let the upper boundary $S$ of $D$ be parameterized by \eqref{Jul28a} with $w\in C^{2,\alpha}_{2,e}(\R)$.
We denote by $\mathbf{U}$ the set of elements
\[
(\psi,w,\Lambda)\; \in\; C^{2,\alpha}_{2,e,0}(\overline{Q})\times C^{2,\alpha}_{2,e}(\R)\times\R_+
\]
such that $w$ satisfies \eqref{A3aa}
and $\psi$ satisfies \eqref{A3ac}.
Here, as above, we use the notation $\psi(U,V)=\psi(x(U,V),y(U,V))$.

Now we can introduce the operator formulation in $(U,V)$ variables. Let
\[
\mathbf{F}(\psi,w,\Lambda):=\frac1{y_U^2+ \kappa^2y_V^2}\bigl(\partial_U^2+\kappa^2\partial_V^2\bigr)\psi
+\omega(\psi)
\]
and
\[
\mathbf{G}(\psi,w,\Lambda):=\frac{1}{2\bigl(y_U^2+\kappa^2y_V^2\bigr)}\bigl(\kappa^2\psi_V^2
+\psi_U^2\bigr)+y-R.
\]
Then
\begin{equation}\label{Jul27a}
(\mathbf{F},\mathbf{G})\;:\; {\mathbf U}\rightarrow C^{0,\alpha}_{2,e}(Q)\times C^{1,\alpha}_{2,e}(\R).
\end{equation}

Let $(\Psi_*(V),d_*,\Lambda_*)$ be a laminar flow in $(U,V)$ variables and $\Lambda_*=2\pi/\tau_*$, where $\tau_*$ is a positive root of the dispersion equation satisfying \textbf{Assumption (A)}.
We represent a general solution to the problem \eqref{Okt17a} as
\begin{equation}\label{Jul14a}
\psi=\Psi_*(V)+\phi(U,V) \ftext{and\,}\, w(U)=d_*+v(U).
\end{equation}
Then we introduce operators
\begin{align*}
&\mathbb{F}(\phi,v,\Lambda)=\mathbf{F}(\Psi_*+\phi,d_*+v,\Lambda),\\
&\mathbb{G}(\phi,v,\Lambda)=\mathbf{G}(\Psi_*+\phi,d_*+v,\Lambda).
\end{align*}
Denote by ${\mathcal U}$ the set of elements
\[
(\phi,v,\Lambda)\; \in\; C^{2,\alpha}_{2,e,0}(\overline{Q})\times C^{2,\alpha}_{2,e}(\R)\times\R_+
\]
such that the functions $w$ and $\psi$, given by \eqref{Jul14a}, satisfy \eqref{A3aa} and \eqref{A3ac} respectively, and
\[
\mathfrak{m}\neq 0 \ftext{on} \overline{Q},\;\;\phi=0 \ftext{for} V=0 \ftext{and\, for} V=1.
\]
Then the operator
\begin{equation}\label{Sep29ab}
(\mathbb{F},\mathbb{G})\;:\; {\mathcal U}\rightarrow C^{0,\alpha}_{2,e}(Q)\times C^{1,\alpha}_{2,e}(\R)
\end{equation}
 is continuous.
Since $(\Psi_*(V),d_*,\Lambda_*)$ is a laminar flow, these functions have the following nice property
\begin{equation}\label{A5b}
\mathbb{F}(0,0,\Lambda)=0 \ftext{and\,} \mathbb{G}(0,0,\Lambda)=0 \ftext{for all} (0,0,\Lambda)\in {\mathcal U}.
\end{equation}

We introduce
\begin{align}
{\mathcal U}_\delta=\bigl\{(\phi,v,\Lambda)\in {\mathcal U}\;:&\;\|\phi\|_{C^{2,\alpha}_{2,e}(\overline{Q_2})}
+\|v\|_{C^{2,\alpha}_{2,e}([-1,1])}\leq\delta^{-1},\notag\\
&\;\delta\leq\Lambda\leq\delta^{-1},\notag\\
&\;\mathfrak{m}\geq\delta,\notag\\
&\;|\nabla_{x,y}\psi|\geq\delta \ftext{on} S,\notag\\
&\;w(U)\geq \delta \ftext{and\,} |\omega(\psi)|+|\omega'(\psi)|+|\omega''(\psi)|\leq \delta^{-1}\bigr\}.\label{A5ba}
\end{align}
Then
\begin{equation*}
{\mathcal U}=\bigcup_{\delta>0}{\mathcal U}_\delta.
\end{equation*}
By Proposition~\ref{POkt26a} the curve \eqref{Nov12a} is simple for all elements of
${\mathcal U}_\delta$ and hence for the set ${\mathcal U}$.
Our main result is the following

\begin{theorem}\label{TA17a} Assume that a laminar flow\/ $(\Psi_*,d_*)$ is chosen such that the dispersion equation \eqref{Jul9a} has a solution $\tau_*>0$ with the corresponding eigenfunction\/ $h(y;\tau_*)$ and that \textbf{Assumption (A)} holds.
Then there exists a mapping
\begin{equation*}
\R\ni t\rightarrow (\phi[t],v[t],\Lambda(t))\in {\mathcal U},
\end{equation*}
where
$(\phi[t],v[t])$ is an even, $2$-periodic vector-function and $(\psi[t],w[t])$ given by \eqref{Jul14a} is a solution to \eqref{Okt17a}. The mapping is real analytic with respect to $t$ (up to a local reparametrization). Furthermore,
\[
\Lambda(0)=\Lambda_*:=\frac{2\pi}{\tau_*},
\]
and for small $t$
\begin{equation}\label{A17aczz}
\begin{aligned}
&v[t](U)=tv_1\cos(\pi U)+O(t^2) \ftext{and}\\
&\phi[t](U,V)=t v_1\gamma(V)\cos(\pi U)+O(t^2),
\end{aligned}
\end{equation}
where $\gamma$ is defined by \eqref{24ab}.
There exist a neighbourhood $W$ of $(0,0,\Lambda_*)$ and $\varepsilon>0$ sufficiently small such that
\begin{multline*}
\{(\phi,v,\Lambda)\in W : (\phi,v)\neq (0,0) \ftext{and\,} (\mathbb{F}(\phi,v,\Lambda),\mathbb{G}(\phi,v,\Lambda))=0\}
\\ {}=\{(\phi(t),v(t),\Lambda(t)) : 0<|t|<\varepsilon\};
\end{multline*}

Moreover, one of the following alternatives occurs:

\smallskip

($\alpha$) for every $j\in \mathbb{N}$, there exists $t_j>0$ such that $(\phi(t),v(t),\Lambda(t))\notin {\mathcal U}_{1/j}$ for all $t\in\R$ with
$|t|>t_j$;

\smallskip

($\beta$) there exists $T >0$ such that $(\phi(t+T),v(t+T),\Lambda(t+T))=(\phi(t),v(t),\Lambda(t))$ for all $t\in \R$.

\smallskip

The bifurcation curve is unique up to reparametrization.
\end{theorem}

\begin{remark} Using \eqref{Jul14a}, we obtain the following asymptotic formulas for the functions $\psi$ and $w$ for small $t$:
\begin{equation}\label{N2b}
\psi[t](U,V)=\Psi_*(Vd_*)+t v_1\gamma(V)\cos(\pi U)+O(t^2),
\end{equation}
and
\begin{equation}\label{N2ba}
w[t](U)=d_*+tv_1\cos(\pi U)+O(t^2).
\end{equation}
\end{remark}

Let us rewrite the formulas \eqref{N2b} and \eqref{N2ba} in $(x,y)$ variables.

We assume that
\[
v(U)=v_1\cos(\pi U) \ftext{and\,} y(U,1)=d+tv_1\cos(\pi U).
\]
Using \eqref{Sep28b} and \eqref{Sep28ba} and that $v_0=0$, we have $Y=\widehat{Y}$, $X=\widehat{X}$ and
\[
y(U,V)=dV+t\widehat{Y}(U,V),\quad \widehat{Y}(U,V)=v_1\frac{\sinh(\pi V/\kappa)}{\sinh(\pi /\kappa)}\cos(\pi U),
\]
and
\[
x(U,V)=\frac{\Lambda U}{2}+t\widehat{X}(U,V),\quad \widehat{X}(U,V)=v_1\frac{\cosh(\pi V/\kappa)}{\sinh(\pi/\kappa)}\sin(\pi U).
\]

Let us transform formula \eqref{Okt15a} to the coordinates $(x,y)$. Using that $x=\Lambda U/2+t\widehat{X}+O(t^2)$, we have
\[
U=\frac{2x}{\Lambda}-At\sin(\tau x)+O(t^2),\quad A=\frac{2v_1}{\Lambda}\frac{\cosh(\pi V/\kappa)}{\sinh(\pi/\kappa)},
\]
and
\begin{equation}\label{N3b}
dV=y-Bt\cos(\tau x)+O(t^2),\quad B=v_1\frac{\sinh(\pi V/\kappa)}{\sinh(\pi/\kappa)},
\end{equation}
where $\tau=\tau(t)=2\pi/\Lambda(t)$.
Using that
\[
\Psi_*(Vd_*)=\Psi_*(y-Bt\cos(\tau x)+O(t^2))=\Psi_*(y)-\Psi_{*y}(y)Bt\cos(\tau x)+O(t^2),
\]
we obtain
\begin{equation}\label{N3a}
\psi[t]=\Psi_*(y)-tv_1\Psi_{*y}(d_*)h(y;\tau_*)\cos(\tau x)+O(t^2).
\end{equation}

The choice of $v_1$ affects only the reparametrization of the bifurcation branch. Usually $v_1$ is chosen to be positive. If we take $B=1$, then taking $V=1$ in \eqref{N3b}, we obtain
\[
y=d+t\cos(\tau x)+O(t^2) \ftext{and\,} y'(x)=-t\tau\sin(\tau x)+O(t^2).
\]
This implies that $y'(x)$ is negative on the half-period.

\section{Proof of Theorem~\ref{TA17a}}\label{S16a}

\subsection{Abstract bifurcation result}\label{S16aa}

Our proof will be based on an abstract result on analytic bifurcations of solutions to a nonlinear operator equation acting in Banach spaces. This section is devoted to the formulation of this result.

Let ${\mathcal X}$ and ${\mathcal Y}$ be Banach spaces, ${\mathcal O}$ be
an open subset of ${\mathcal X}\times {\R}$ and
\begin{equation}\label{Okt19a}
F :{\mathcal O}\to {\mathcal Y} \ftext{be a real-analytic function.}
\end{equation}
Consider the equation
\begin{equation}\label{A5aa}
F(\Phi,\lambda)=0,\quad (\Phi,\lambda)\in {\mathcal O}.
\end{equation}
We assume that
\begin{equation}\label{A5ab}
F (0,\lambda)=0 \ftext{for all} (0,\lambda)\in {\mathcal O}.
\end{equation}
The goal is to describe solutions of \eqref{A5aa} different from the trivial solutions satisfying \eqref{A5ab}.
The abstract result used here
 is the global bifurcation
theorem for real-analytic operators presented by Buffoni
and Toland~\cite{BTT}, Theorem~9.1.1. We then utilize a slightly corrected and modified version due to Constantin, Strauss and Varvaruca~\cite{CSrVar}, which is more suitable for our purpose. We note that the part of this theorem concerning the structure and properties of the bifurcation curve near the first bifurcation point was studied by Crandall and Rabinowitz~\cite{CR}; see also Kielh\"{o}fer~\cite{Ki1}.

\begin{theorem}[Analytic bifurcation theory]\label{TA17aa} Suppose that

{\rm($H_1$)} for some $\lambda_*\in \R$, the kernel of the linear operator
\[
\partial_\Phi F (0,\lambda_*)\,:\,{\mathcal X}\rightarrow {\mathcal Y}
\]
is one-dimensional, with nullspace
spanned by $\Phi_*$, and the transversality condition,
\begin{equation}\label{N12a}
\partial^2_{\Phi,\lambda}F(0,\lambda_*)(\Phi_*,1)\ \mbox{is not in the image of\/}\ \partial_\Phi F (0,\lambda_*),
\end{equation}
both hold;

{\rm($H_2$)} $\partial_\Phi F (\Phi,\lambda)$ is a Fredholm operator of index zero for any $(\Phi,\lambda)\in {\mathcal O}$ such that
$F(\Phi,\lambda)=0$;

{\rm($H_3$)} for some sequence $({\mathcal O}_j)_{j\in \mathbb{N}}$ of bounded closed subsets of ${\mathcal O}$ with ${\mathcal O}=\bigcup_{j\in \mathbb{N}}{\mathcal O}_j$,
the set $\{(\Phi,\lambda)\in {\mathcal O}\,:\,F (\Phi,\lambda)=0\}\bigcap {\mathcal O}_j$ is compact for each $j\in \mathbb{N}$.

Then there exists in ${\mathcal O}$ a continuous curve $K=\{(\Phi(s),\lambda(s)):s\in\R\}$ of solutions to
$F(\Phi,\lambda)=0$ such that:

{\rm($C_1$)} $(\Phi(0),\lambda(0))=(0,\lambda_*)$;

{\rm($C_2$)} $\Phi(s)=s\Phi_*+o(s)$ in ${\mathcal X}$, as $s\to 0$ for $|s|<\varepsilon$;

{\rm($C_3$)} there exists a neighbourhood $W$ of $(0,\lambda_*)$ and $\varepsilon>0$ sufficiently small such that
\[
\{(\Phi,\lambda)\in W : \Phi\neq 0 \ftext{and\,}  F(\Phi,\lambda)=0\}=\{(\Phi(s),\lambda(s)) : 0<|s|<\varepsilon\};
\]

{\rm($C_4$)} $K$ has a real-analytic reparametrization locally around each of its points;

{\rm($C_5$)} one of the following alternatives occurs:

{\rm($\alpha$)} for every $j\in \mathbb{N}$, there exists $s_j>0$ such that $(\Phi(s),\lambda(s))\notin {\mathcal O}_j$ for all $s\in\R$ with
$|s|>s_j$;

{\rm($\beta$)} there exists $T >0$ such that $(\Phi(s+T),\lambda(s+T))=(\Phi(s),\lambda(s))$ for all $s\in \R$.

Moreover, such a curve of solutions to $F(\Phi,\lambda)=0$ having the properties {\rm($C_1$)--($C_5$)}
is unique (up to reparametrization).
\end{theorem}

In order to apply this theorem, we choose
\[
{\mathcal X}=C^{2,\alpha}_{2,e,0,0}(\overline{Q})\times C^{2,\alpha}_{2,e}(\R),\quad {\mathcal Y}=C^{0,\alpha}_{2,e}(\overline{Q})\times C^{1,\alpha}_{2,e}(\R),\quad {\mathcal O}={\mathcal U},
\]
where
\[
C^{2,\alpha}_{2,e,0,0}(\overline{Q})=\{\phi\in C^{2,\alpha}_{2,e,0}(\overline{Q})\,:\,\phi(U,1)=0\},
\]
and
\begin{equation*}
{\mathcal O}_j={\mathcal U}_{1/j},
\end{equation*}
\[
\Phi=(\phi,v),\quad \lambda=\Lambda.
\]

Furthermore,
\begin{equation*}
F(\Phi,\lambda)=(\mathbb{F}[\phi,v,\Lambda],\mathbb{G}[\phi,v,\Lambda]).
\end{equation*}
By \eqref{A5b} the property \eqref{A5ab} is true.

To show the analyticity of the mapping \eqref{Okt19a}, we first demonstrate the analyticity of the function $\omega(\psi)$. Let $\psi_0\in C^{2,\alpha}_{2,e,0}(\overline{Q})$ and set $K=\psi_0(\overline{Q_+})$. Because of the compactness of $K$, one can choose $r_0>0$ such that the series
\[
\omega(\psi_0+t\phi)=\omega(\psi_0)+\sum_{ j\geq 1}\frac{\omega^{(j)}(\psi_0)}{j!}(t\phi)^j
\]
converges for $\|\phi\|_{C^{0,\alpha}(\overline{Q_+})}\leq r_0$. Since the functions $x[w,\kappa]=\Lambda U/2+\widehat{x}[w,\kappa]$ and $y[w,\kappa]$ are linear with respect to $w$, when $\kappa$ is fixed, and the coefficient of the second-order operator in (\ref{M29a}) and (\ref{M29aa}) is equal to $\kappa^2=(\Lambda/2w_0)^2$, the mapping
\[
 C^{k,\alpha}_{2,e}([0,1])\times (0,\infty)\ni(w,\Lambda)\to (x_U,x_V,y)\in C^{k-1,\alpha}_{2,e}(\overline{Q})\times C^{k-1,\alpha}_{2,odd}(\overline{Q})\times C^{k,\alpha}_{2,e}(\overline{Q})
\]
is analytic with respect to $(w,\Lambda)$ in the set $\{w>0,\Lambda >0, \mathfrak{m}>0\}$. This implies the analyticity of the mapping \eqref{Sep29ab}.

Let us verify the properties ($H_1$)--($H_3$) in the above theorem.

\subsection{Small amplitude water waves. Condition ($H_1$).}\label{SN27a}

The Fr\'echet derivative at the laminar solution $(\Psi_*,d_*,\Lambda_*)$ is given by \eqref{Jun29b} and \eqref{Jun29bz}, with $\psi=\Psi_*$ and $\Lambda=\Lambda_*$. The kernel of the Fr\'echet derivative is spanned by $(\phi_*,v_*)$, where $v_*$ and $\phi_*$ are given by \eqref{N25b} and \eqref{N25a},  respectively, and is one-dimensional according to \textbf{Assumption (A)}. Let us verify the transversality condition \eqref{N12a}. According to \eqref{Jul6bb} and \eqref{Jul6bbz}
\begin{equation}\label{N25ba}
{\mathcal F}(\phi,v,\Lambda)=\bigl(\partial_x^2+\partial_y^2+\omega'(\Psi_*)\bigr)u
\end{equation}
and
\begin{equation}\label{N25bb}
{\mathcal G}(\phi,v;\Lambda)=\Psi_{*y}u_y-\boldsymbol\rho_*\,u \ftext{for} y=d,
\end{equation}
where $\phi$ and $u$ are related by $\phi=u+\Psi_{*y}Y[v]$, where $\phi$, $u$ and $v$ are subject to \eqref{Sep28aa}.

Then the image is contained in the set of $(f,g)\in {\mathcal Y}$ subject to
\begin{equation*}
\int_0^{d_*}\!\int_{-\Lambda_*/2}^{\Lambda_*/2}fu_*\,\D x\D y-\int_{-\Lambda_*/2}^{\Lambda_*/2}g\,u_*\frac{\D x}{\Psi_{*y}(d_*)}=0.
\end{equation*}
Indeed,  by using the Green formula together with \eqref{N25ba} and \eqref{N25bb}, it can be verified that
\begin{equation*}
\int_0^{d_*}\!\int_{-\Lambda_*/2}^{\Lambda_*/2}{\mathcal F}(\phi,v,\Lambda_*)u_*\,\D x\D y-\int_{-\Lambda_*/2}^{\Lambda_*/2}{\mathcal G}(\phi,v;\Lambda_*)\,u_*\frac{\D x}{\Psi_{*y}(d_*)}=0.
\end{equation*}

To verify the transversality condition, we note that
\begin{equation*}
{\mathcal F}(\phi_*,v_*,\Lambda)=-v_1\cos(\tau x)\Psi_{*y}(d_*)\bigl(-\tau^2+\partial_y^2+\omega'(\Psi_*)\bigr)h(y;\tau_*),
\end{equation*}
where, as before, $\tau=2\pi/\Lambda$. Since $\partial_\Lambda=-\frac{2\pi}{\Lambda^2}\partial_\tau$, the derivative $\partial_\lambda$ (which corresponds to $\partial_\Lambda$ in our case) in \eqref{N12a} can be replaced by $\partial_\tau$. Furthermore,
\begin{equation*}
{\mathcal F}_{\tau}(\phi_*,v_*,\Lambda)=\partial_{\tau}({\mathcal F}(\phi_*,v_*,\Lambda)),
\end{equation*}
and hence
\begin{equation*}
{\mathcal F}_{\tau}(\phi_*,v_*,\Lambda)=-v_1\cos(\tau x)\Psi_{*y}(d_*)(-2\tau )h(y;\tau_*) \ftext{for} \Lambda=\Lambda_*.
\end{equation*}
Here we have differentiated only the explicit dependence on $\tau$. The relation $\phi=u+\Psi_{*y}Y[v]$ depends on $\Lambda$
also through the operator $\widehat{Y}$ (via the coefficient $\kappa=\Lambda/(2d_*)$), which contributes additional terms to ${\mathcal F}_\tau$ and ${\mathcal G}_\tau$ ; these
terms cancel each other in the integral identity below by the Green formula.

Similarly,
\begin{equation*}
{\mathcal G}_{\tau}(\phi_*,v_*,\Lambda)=-v_1\Psi_{*y}(d_*)\partial_\tau(\Psi_{*y}(d_*)\partial_y-\boldsymbol\rho_*)(\cos(\tau x)h(y;\tau_*))|_{y=d_*} \ftext{for} \Lambda=\Lambda_*.
\end{equation*}
Now, differentiating the first equation in \eqref{Jul6bc} with respect to $\tau$, we obtain
\begin{equation*}
\bigl(-\tau^2+\partial_y^2+\omega'(\Psi_*)\bigr)h_\tau(y;\tau)-2\tau h(y;\tau)=0.
\end{equation*}
Therefore,
\begin{align*}
&\int_0^{d_*}\!\int_{-\Lambda_*/2}^{\Lambda_*/2}{\mathcal F}_{\tau}(\phi,v,\Lambda)u_*\,\D x\D y-\int_{-\Lambda_*/2}^{\Lambda_*/2}{\mathcal G}_{\tau}(\phi,v,\Lambda)u_*\frac{\D x}{\Psi_{*y}(d_*)}\\
&\qquad=-\frac{v^2_1\Lambda_*}{2}\Psi_{*y}(d_*)^2\int_0^{d_*}(\partial_y^2-\tau^2+\omega'(\Psi_*))h_\tau(y;\tau_*)\, h(y;\tau_*)\,\D y\\
&\qquad=-\frac{v^2_1\Lambda_*}{2}\Psi_{*y}(d_*)^2h_{y\tau}
=-\frac{v^2_1\Lambda_*}{2}\Psi_{*y}(d_*)\sigma_\tau(\tau_*).
\end{align*}
Applying Lemma \ref{LN26a}(i), we conclude that the right-hand side does not vanish.
This proves $(H_1)$.

The conditions of Theorem~\ref{TA17aa} are verified in the order $(H_1)$, $(H_3)$, $(H_2)$, since the proof of the Fredholm property $(H_2)$ in Sect.~\ref{S16ac} uses the a priori estimate established in Sect.~\ref{S16ab} (Lemma~\ref{LOkt1a}).

\subsection{Compactness property. Condition ($H_3$).}\label{S16ab}

\begin{lemma}\label{LOkt1a} Let $(\phi,v,\Lambda)\in {\mathcal U}_\delta$ and the element $(\psi,w,\Lambda)$, given by \eqref{Jul14a},
 satisfy \eqref{K2a}. Then $\psi\in C^{3,\alpha}_{\Lambda,e}(D)$, $w\in C^{3,\alpha}_{2,e}(\R)$ and there exists a constant
$C$ depending on $\delta$, $R$ and $\|\Psi_*\|_{C^{3,\alpha}[0,d_*]}$ such that
\begin{equation}\label{A2a}
\|\psi\|_{C^{3,\alpha}(\overline{Q_2})}+\|w\|_{C^{3,\alpha}([-1,1])}\leq
C.
\end{equation}

\end{lemma}
\begin{proof}
Let $(x_0,y_0)$ belong to $S$. We introduce a new Cartesian coordinate system centered at $(x_0,y_0)$ and with the orthonormal basis vectors $\hat{e}_1$ and $\hat{e}_2$.
The vector $\hat{e}_1$ is tangential to $S$ at the point $(x_0,y_0)$ directed to the right of the origin and the vector $\hat{e}_2$ is the outward unit normal to $S$ at the same point.
Then any point on the plane can be represented as $\tilde{x}\hat{e}_1+\tilde{y}\hat{e}_2$. We can write $\hat{e}_1=(\cos\theta,\sin\theta)$ and $\hat{e}_2=(-\sin\theta,\cos\theta)$ with a certain angle $\theta$.
In particular,
\[
(x,y)=(x_0,y_0)+\tilde{x}\hat{e}_1+\tilde{y}\hat{e}_2,
\]
where
\begin{align*}
\tilde{x}&=(x-x_0,y-y_0)\cdot \hat{e}_1=(x-x_0)\cos\theta+(y-y_0)\sin\theta,\\
\tilde{y}&=(x-x_0,y-y_0)\cdot \hat{e}_2=-(x-x_0)\sin\theta+(y-y_0)\cos\theta
\end{align*}
and
\begin{align*}
x-x_0&=(\tilde{x}\hat{e}_1+\tilde{y}\hat{e}_2)\cdot (1,0)=\tilde{x}\cos\theta-\tilde{y}\sin\theta,\\
y-y_0&=(\tilde{x}\hat{e}_1+\tilde{y}\hat{e}_2)\cdot (0,1)=\tilde{x}\sin\theta+\tilde{y}\cos\theta.
\end{align*}

Assume first that $\psi_n>0$ on $S$.
We apply the partial hodograph transformation in a neighborhood of the point $(x_0,y_0)$:
\[
q=\tilde{x},\quad p=\psi(\tilde{x},\tilde{y}),\quad h=\tilde{y}.
\]
Then
\[
q_{\tilde{x}}=1,\quad q_{\tilde{y}}=0,\quad p_{\tilde{x}}=\psi_{\tilde{x}},\quad p_{\tilde{y}}=\psi_{\tilde{y}},
\]
and
\begin{equation*}
\psi_{\tilde{x}}=-\frac{h_q}{h_p},\quad \psi_{\tilde{y}}=\frac{1}{h_p},\quad \D\tilde{x}\D\tilde{y}=h_p\,\D q\D p.
\end{equation*}
In the new coordinates the surface near the point $(x_0,y_0)$ is given by $h(q,1)$.

System \eqref{K2a} in the new variables and in a neighborhood of the point $(x_0,y_0)$ takes the form
\begin{equation}\label{Okt7az}
\begin{aligned}
&(1+h_q^2)h_{pp}-2h_ph_qh_{pq}+h_p^2h_{qq}-\omega(p)h_p^3=0 \ftext{in} Q_*,\\
&1+h_q^2-2h_p^2(R-y_0-q\sin\theta-h\cos\theta)=0 \ftext{for} p=1.
\end{aligned}
\end{equation}
Here
\[
Q_*=\{(q,p)\,:\,q\in (-\chi,\chi)\,,\;\;p\in (1-\chi,1)\},
\]
where $\chi$ is a positive number such that $\psi_{\tilde{y}}\geq\delta/2$ in $Q_*$. This choice of $Q_{*}$ is possible because of the assumption $(\phi,v,\Lambda)\in {\mathcal U}_\delta$, which is equivalent to the validity of the inequalities \eqref{A5ba} and, in particular, implies
$|\nabla\psi(0,0)|\geq\delta$ and the first inequality in \eqref{A5ba}. In order to apply a local estimate to improve smoothness properties of the function $h$, we differentiate the equations in \eqref{Okt7az} with respect to $q$:
\begin{equation*}
\begin{aligned}
&L\widehat{h}+2h_qh_{qq}h_{pp}-2(h_{pq}h_q+h_ph_{qq})h_{pq}
+2h_ph_{pq}h_{qq}-3\omega(p)h_p^2h_{pq}=0 \ftext{in} Q_*,\\
&2h_q\widehat{h}_q+4h_p\widehat{h}_p(R-y_0-q\sin\theta-h\cos\theta)
-2h_p^2(\sin\theta+h_q\cos\theta)=0 \ftext{for} p=1.
\end{aligned}
\end{equation*}
Here $\widehat{h}=h_q$ and
\[
L\widehat{h}=(1+h_q^2)\widehat{h}_{pp}-2h_ph_q\widehat{h}_{pq}+h_p^2\widehat{h}_{qq}.
\]
Now the local estimate (see~\cite{LU} and~\cite{ADN}) gives
\[
\|\widehat{h}\|_{C^{2,\alpha}(B((0,1),\varrho))}\leq C(\delta,\hat{\delta}),\quad\hat{\delta}=\|\Psi_*\|_{C^{3,\alpha}[0,d_*]},
\]
where $B((0,1),\varrho)$ is the disc with center at the point $(0,1)$ and of radius $\varrho$, which depends on $\delta$. This implies, in particular, that $h(q,1)$ is of class $C^{3,\alpha}$ in a \mbox{$\delta/2$-neighbor}\-hood of the point $(x_0,y_0)$. This proves that the boundary of the domain $D$ belongs to~$C^{3,\alpha}$.

Now we can apply local estimates for the domain $D$ in the variables $(x,y)$, see~\cite{ADN}, which leads to the estimate
\begin{equation*}
\|\psi\|_{C^{3,\alpha}(\overline{D_\Lambda})}+\|w\|_{C^{3,\alpha}([-1,1])}\leq C,
\end{equation*}
where $C$ depends on $\delta$, $R$ and $\omega$.

Since the boundary $S$ is of class $C^{3,\alpha}$, the functions $U(x,y)$ and $V(x,y)$ are also of class $C^{3,\alpha}$ and hence the functions $x(U,V)$ and $y(U,V)$ are also of class $C^{3,\alpha}$.
Returning to the variables $U$ and $V$, and using local estimates, we arrive at the estimate \eqref{A2a}.

The case $\psi_n<0$ on $S$ is handled in an entirely analogous manner.
\end{proof}

Since the embedding $C^{3,\alpha}(\overline{Q_2})\times C^{3,\alpha}([-1,1])\subset C^{2,\alpha}(\overline{Q_2})\times C^{2,\alpha}([-1,1])$ is compact,
we arrive at the following result.

\begin{corollary}
The set $\{(\phi,v,\Lambda)\in {\mathcal O}\,:\,F (\phi,v,\Lambda)=0\}\bigcap {\mathcal O}_j$ is compact for each $j\in \mathbb{N}$.
\end{corollary}

This establishes property ($H_3$).

\subsection{Fredholm property of the operator (\ref{Jul27a}). Condition ($H_2$).}\label{S16ac}

Consider the Fr\'{e}chet derivative
\begin{equation}\label{A2aa}
({\mathcal F},{\mathcal G})\,:\;C^{2,\alpha}_{2,e,0,0}(\overline{Q})\times C^{2,\alpha}_{2,e}(\R)\rightarrow C^{0,\alpha}_{2,e}(Q)\times C^{1,\alpha}_{2,e}(\R),
\end{equation}
where the linear operators ${\mathcal F}$ and ${\mathcal G}$ are defined by \eqref{Jun29b} and \eqref{Jun29bz} respectively.

\begin{lemma} Let $(\psi,w,\Lambda)\in {\mathcal U}$ and suppose it satisfies \eqref{Okt17a}. Then \eqref{A2aa} is a Fredholm operator of index zero.
\end{lemma}
\begin{proof} Let us apply the change of variables \eqref{A7a}. Then the operators in \eqref{A2aa} are transformed into the operators \eqref{Sep7a} and \eqref{Set23a}. By Lemma~\ref{LOkt1a}, $\psi\in C^{3,\alpha}_{\Lambda,e}(\overline{D})$ and $w\in C^{3,\alpha}_{2,e}(\R)$, which implies $\boldsymbol\rho\in C^{1,\alpha}(S)$ and the surface $S$ is of the class $C^{3,\alpha}$.  The operator \eqref{Sep7a}:
\[
(\Delta+\omega'(\psi),\nabla\psi\cdot\nabla -\boldsymbol\rho):C^{2,\alpha}_{\Lambda,e,0}(D)\rightarrow C^{0,\alpha}_{\Lambda,e}(D)\times C^{1,\alpha}_{\Lambda,e}(S)
\]
is Fredholm because it is a self-adjoint operator with the Robin boundary conditions on the free surface and the Dirichlet boundary condition on the bottom, if it is considered in $L^2$-spaces.
Since $\boldsymbol\rho\in C^{1,\alpha}(S)$, the Fredholm property in H\"{o}lder spaces is a standard consequence of local estimates of elements of the kernel and co-kernel of the operator, see \cite{ADN}.

The Fredholm property of the operator \eqref{Set23a} is established in Proposition~\ref{POkt23a}, where it is proved that this operator is an isomorphism.

\end{proof}

\subsection{Completion of the proof}\label{S16ad}

We have verified the properties $(H_1)$--$(H_3)$, and Theorem~\ref{TA17a} follows from Theorem~\ref{TA17aa}.

To prove the asymptotic formulas \eqref{A17aczz}, where $(\Psi_*,d_*)$ is a laminar flow, $\tau_*$ is the root of the dispersion equation and $\Lambda_*$ is the corresponding period,
 we apply $(C_2)$ of Theorem~\ref{TA17aa}, which says that the asymptotics of elements of the bifurcation branch near the laminar solution has the form
\begin{equation}\label{Okt15a}
\psi[t]=\Psi_*(Vd_*)+t \phi+O(t^2),
\end{equation}
where $\phi$ is the kernel of the Fr\'{e}chet derivative \eqref{Jun29b}, \eqref{Jun29bz}. This kernel is described at the end of Sect.~\ref{SectOkt26a}:
\[
\phi=u+v_1\Psi_{*y}(Vd_*)\widehat{Y}[v]=v_1\gamma(V)\cos\pi U,
\]
where $\gamma$ is given by \eqref{24ab}. This formula coincides with \eqref{A17aczz}.

In the next subsection we show when the property ($\beta$) in Theorem~\ref{TA17aa} does not hold.

\subsection{When the option $(\beta)$ in Theorem~\ref{TA17aa} is not possible.}\label{S16b}

Assume that we are in the framework of Lemma~\ref{LA19a}, part (I). Then there exists a root $\tau_*>0$ and the corresponding eigenfunction $h(y;\tau_*)>0$ on $(0,d_*]$.

Differentiating \eqref{N3a} with respect to $x$, we obtain
\[
\psi_x[t]=tv_1\Psi_{*y}(d_*)\tau_*h(y;\tau_*)\sin(\tau x)+O(t^2),
\]
which implies the positivity (negativity) of $\psi_x$ for $x\in (0,\Lambda/2)$, $y>0$ and $(x,y)\in \overline{D_+}$ for small $t>0$ and $v_1>0$ ($v_1<0$).

As is shown in~\cite{Koz1Loop}, Sect.~3.3, the function $\psi_x$ has the same sign for $x\in (0,\Lambda/2)$, $y>0$ and $(x,y)\in \overline{D_+}$ along the bifurcation branch and hence the bifurcating branch cannot be periodic (see~\cite{Koz1Loop}, Sect.~3.3). Thus in this case the option $(\beta)$ in Theorem~\ref{TA17aa} is not valid. Therefore, at least one of the following events inevitably occurs along some sequence $\{t_j\}$ such that $t_j\to\infty$ as $j\to\infty$:

\medskip
$\bullet$ increase in norms: $\|\phi\|_{C^{2,\alpha}}+\|v\|_{C^{2,\alpha}}\to\infty$;

\medskip
$\bullet$ period degeneracy: $\Lambda\to 0$ or $\Lambda\to\infty$;

\medskip
$\bullet$ degeneracy of the Jacobian of a change of variables: $\mathfrak{m}\to 0$;

\medskip
$\bullet$ stagnation on the free surface: $|\nabla_{x,y}\psi|\to 0$;

\medskip
$\bullet$ touching the bottom: $w\to 0$;

\medskip
$\bullet$ the image of $\psi$ falling outside the domain of $\omega$: $|\omega(\psi)|+|\omega'(\psi)|+|\omega''(\psi)|\to\infty$.

\medskip
These options are equivalent to the option $(\alpha)$ in Theorem~\ref{TA17aa}.

\appendix
\section{Appendix}\label{App1}

Introduce the set ${\mathcal A}_\sharp$ of functions $\xi+i\zeta$ in
$\overline{Q_+}$
 satisfying
 \begin{equation}\label{N11a}
 \xi_V=-\frac{1}{\kappa}\zeta_U,\quad\xi_U=\kappa\zeta_V \ftext{in} \overline{Q_+},
 \end{equation}
 together with
\begin{equation}\label{Sep20a}
\zeta(0,V)=\zeta(1,V)=0,\quad\zeta(U,0)=0,
\end{equation}
and
\begin{equation}\label{Sep20az}
\xi_U(0,V)=\xi_U(1,V)=0,\quad\xi_V(U,0)=0.
\end{equation}
This set is an algebra, closed with respect to multiplication and inversion. Indeed,
the change of variables $\tilde{U}=\kappa U$ reduces \eqref{N11a} to the Cauchy--Riemann equations, which remain true for the product of two elements and for the inverse. Preservation of the boundary conditions \eqref{Sep20a} and \eqref{Sep20az} for the product and the inverse is verified by direct calculation.

Introduce also the set ${\mathcal A}_0$ of functions $\xi+i\zeta$ in $\overline{Q_+}$ satisfying \eqref{N11a} and the boundary conditions
\begin{equation*}
\zeta_U(0,V)=\zeta_U(1,V)=0,\quad\zeta(U,0)=0,
\end{equation*}
and
\begin{equation*}
\xi(0,V)=\xi(1,V)=0,\quad\xi_V(U,0)=0.
\end{equation*}
In order to show that functions from this newly introduced set
 satisfy
\begin{equation}\label{Sep20aa}
v_0:=\int_0^1 v(U)\,\D U=0,\quad v(U):=\zeta(U,1),
\end{equation}
we proceed as follows. Consider the function
\[
\wp(V)=\int_0^1 \zeta(U,V)\,\D U.
\]
We have $\wp(0)=0$ and
\[
\wp'(V)=\int_0^1 \zeta_V(U,V)\,\D U=\frac{1}{\kappa}\int_0^1 \xi_U(U,V)\,\D U=\frac{1}{\kappa}(\xi(1,V)-\xi(0,V))=0.
\]
Therefore $\wp(1)=0$, which proves \eqref{Sep20aa}.

One can directly verify that ${\mathcal A}_0$ is a module over ${\mathcal A}_\sharp$. Moreover, the elements in ${\mathcal A}_0$ are uniquely defined by $v(U)$ subject to \eqref{Sep20aa}.

An important example of such functions is
$x_U+iy_U$, which belongs to ${\mathcal A}_\sharp$; the function $X[v]+iY[v]$, where $v$ satisfies \eqref{Sep20aa}, belongs to ${\mathcal A}_0$.

\begin{proposition}\label{POkt3a}
Let $v\in C^{k,\alpha}_{2,e}$ and
\begin{equation*}
\int_0^1 v(U)\,\D U=0.
 \end{equation*}
Then there exists a unique $\xi+i\zeta\in {\mathcal A}_0$
satisfying
\[
\zeta(U,1)=v(U) \ftext{for} U\in\R.
\]
\end{proposition}
\begin{proof} The condition $v\in C^{k,\alpha}_{2,e}$ means that $v$ is the restriction to $[0,1]$ of a $2$-periodic, even function from $C^{k,\alpha}(\R)$. Then
the functions $\zeta$ and $\xi$ are constructed by using the formulas \eqref{Sep28b} and \eqref{Okt28a} from Sect.~\ref{Sect3a}, where $w=v$, $w_0=0$. The required smoothness is obtained by application of local estimates. To prove uniqueness we assume that $v=0$. Then
\[
\int_{Q_+}\zeta\Delta\zeta\,\D U\D V=-\int_{Q_+}|\nabla\zeta|^2\,\D U\D V=0,
\]
and hence $\zeta=0$ and $\xi=0$ since $v=0$.
\end{proof}

\begin{remark}\label{ROkt14a} Assume that $v\in C^{k,\alpha}_{2,e}(\R)$, $k=1,2,\ldots$, $\alpha\in (0,1)$. Then the solution $\zeta$ can be extended to $\overline{Q}$ as the $2$-periodic, even solution to
\begin{equation*}
\begin{aligned}
&\kappa^2 \zeta_{VV}+\zeta_{UU}=0 \ftext{in} Q,\\
&\zeta(U,0)=0,\quad\zeta(U,1)=v,
\end{aligned}
\end{equation*}
belonging to $C^{k,\alpha}_{2,e}(Q)$. Moreover, the function $\xi$ can be extended to $\overline{Q}$ as the $2$-periodic, odd solution to
\begin{equation*}
\begin{aligned}
&\kappa^2 \xi_{VV}+\xi_{UU}=0 \ftext{in} Q,\\
&\xi(U,0)=0,\quad\partial_V\xi(U,1)=-\frac{1}{\kappa}\partial_Uv(U),
\end{aligned}
\end{equation*}
belonging to $C^{k,\alpha}_{2,odd}(Q)$.
\end{remark}

\section*{Acknowledgments}

\noindent The research of O.\,V.~Motygin is funded by the Ministry of Science and Higher Education of the Russian Federation through project No.~124040800009-8.

\printbibliography

\end{document}